\documentclass[a4paper]{amsart}

\usepackage{amssymb,lmodern}

\newtheorem{theorem}{Theorem}
\newtheorem{lemma}[theorem]{Lemma}
\newtheorem{corollary}[theorem]{Corollary}
\theoremstyle{remark}
\newtheorem*{example}{Example}

\newcommand{\R}{\mathbb{R}}
\newcommand{\supp}{\operatorname{supp}}
\newcommand{\dist}{\operatorname{dist}}
\newcommand{\capv}{\operatorname{cap}_p}
\newcommand{\SobCap}{\operatorname{Cap}_{p,s}}

\begin{document}

\title[Boundary Harnack principle on uniform domains]{Boundary Harnack principle for $p$-harmonic functions on uniform domains}
\author{Takanobu Hara}
\address{Mathematical Institute, Tohoku University, Sendai 980-8578, Japan}
\date{\today}

\begin{abstract}
We establish a scale-invariant boundary Harnack principle for positive $p$-harmonic functions on uniform domains.
The proof uses a De Giorgi iteration in which tests at two levels of the quotient yield a bound
for the gradients of both functions.
The comparison extends to homogeneous monotone operators with admissible weights, although the quotient
of two positive solutions in this class need not have a boundary limit.
We also show that the boundary Harnack principle characterizes uniformity among bounded John domains satisfying
the $p$-capacity density condition.
\end{abstract}

\maketitle

\section{Introduction}

The boundary Harnack principle is a fundamental result in potential theory that describes the relative behavior of
positive harmonic functions near a portion of the boundary of a domain on which they both vanish. Its validity is closely related to the geometry of the
domain. Applications to boundary regularity, free boundary problems, and the study of singular solutions
have motivated extensions of the principle to nonlinear elliptic equations. Nevertheless, establishing the
principle remains a difficult problem even for the $p$-Laplace equation, a basic model in the calculus of variations.

For harmonic functions, the theory extends from Lipschitz domains \cite{Dahlberg,Wu,BassBurdzyProbabilistic} to
nontangentially accessible domains \cite{JK}, twisted H\"{o}lder domains of order greater than $1/2$ and at most $1$
\cite{BassBurdzyTwisted}, and uniform domains \cite{Aikawa}. Related results treat linear elliptic equations near
Lipschitz boundaries \cite{Ancona,CFMS,Safonov} and abstract classes of supersolutions on diameter-uniform domains
\cite[Theorem~5.1 and Example~6.2]{HaraBHP}.

For $p$-harmonic functions, comparison on subdomains bounded by planar crosscuts and doubling of boundary measures yield
boundary Harnack estimates on domains bounded by quasicircles \cite[Lemma~2.16]{BL}. In higher dimensions, tangent-ball
barriers give linear boundary decay on $C^{1,1}$ domains \cite{AKSZ}, while linearization along deformations of
capacitary potentials yields a boundary Harnack principle on Lipschitz domains \cite{LN}. Boundary H\"{o}lder estimates for
ratios hold on Lipschitz domains \cite{LNMartin}, on certain Reifenberg-flat and Ahlfors regular NTA domains
\cite{LNbeyond}, and in complements of sufficiently flat $n_0$-dimensional Reifenberg sets for $1\le n_0\le n-2$ and $p>n-n_0$
\cite{LNlow}. The coefficients of the linearized equation depend on the gradients of the capacitary potentials along the
deformation. Applying this method on arbitrary uniform domains would require control of these coefficients from the
uniformity assumptions alone. To our knowledge, a scale-invariant boundary Harnack principle for the
nonlinear $p$-Laplacian has not previously been established for Euclidean domains under the sole geometric
assumption of uniformity.

In this paper, we establish a scale-invariant boundary Harnack principle for positive $p$-harmonic functions on Euclidean
uniform domains for every $1<p<\infty$. This extends the boundary Harnack principle for harmonic functions on
uniform domains \cite{Aikawa}. Under the Sobolev boundary condition in Theorem~\ref{thm:bhp}, the estimate \eqref{eq:bhp} requires no capacity
density condition and holds even for points in different components of $D\cap B(\xi,r)$. We give an explicit bound for the constant in the boundary Harnack principle in terms of the
uniformity constants. The comparison also yields two-sided bounds for the associated
boundary Riesz measures under the same hypotheses (Corollary~\ref{cor:riesz-comparison}).
Among bounded John domains satisfying the $p$-capacity density condition, uniformity is also necessary
for the scale-invariant boundary Harnack principle for bounded positive $p$-harmonic functions
(Theorem~\ref{thm:converse}).

A domain $D\subsetneq\R^{n}$ is uniform with constants $A_1\ge1$ and $A_2\ge1$ if any
two points $x$ and $y$ in $D$
can be joined by a rectifiable curve $\gamma$ of length at most $A_1|x-y|$
such that, at each point $z$ along the curve, the shorter of the two subarcs joining $z$
to the endpoints has length at most $A_2\delta_D(z)$, where $\delta_D(z)=\dist(z,\partial D)$.

\begin{theorem}\label{thm:bhp}
Let $n\ge2$ and $1<p<\infty$. Suppose $D\subsetneq\R^{n}$ is uniform with constants $A_1$ and $A_2$. Set $L=8(1+A_1)$. There is a constant $C=C(n,p,A_1,A_2)$ with the following property. Fix $\xi\in\partial D$ and
$0<r<\operatorname{diam}D/16$. Let $u$ and $v$ be positive $p$-harmonic functions in
$D\cap B(\xi,Lr)$ with local zero Sobolev boundary values on $\partial D\cap B(\xi,Lr)$
(see Section~\ref{sec:geometry}).
Then every pair of points $x$ and $y$ in $D\cap B(\xi,r)$ satisfies
\begin{equation}\label{eq:bhp}
C^{-1}\frac{u(y)}{v(y)}\le \frac{u(x)}{v(x)}
\le C\frac{u(y)}{v(y)}.
\end{equation}
The constant can be chosen to satisfy
\[
C\le (2A_1A_2)^{cA_2}\exp\bigl(c A_2^{n+1}\log(2A_2)\bigr),
\]
where $c$ depends only on $n$ and $p$.
\end{theorem}

The proof begins with estimates for a positive $p$-harmonic function $h$
normalized at an interior point. Harnack chains and boundary layer estimates
\cite[Remark~4.2 and Lemma~4.4]{AikawaShanmugalingam} give integrability of a negative
power of $h$ and hence a Sobolev inequality for the quotient. We then test the equations
for $u$ and two multiples of $h$. Monotonicity allows us to combine the two estimates to bound the gradients
of both functions on the higher superlevel set of the quotient. This controls the energy of the truncation
at the higher level and allows the iteration to proceed. Applying the resulting bound in both orders gives
the boundary comparison. In Section~\ref{sec:absorption}, we extend the comparison to homogeneous monotone
operators with admissible weights (Theorem~\ref{thm:convex-weighted-bhp}), equations with potentials of either sign satisfying suitable form bounds (Theorem~\ref{thm:potential}), and problems with mixed Dirichlet--Robin boundary conditions.
Section~\ref{sec:quotient-discontinuity} gives an example under the hypotheses of Theorem~\ref{thm:convex-weighted-bhp}
in which two positive solutions vanish at the origin, yet their quotient has distinct limits along two rays
approaching the origin. The weighted capacity density condition holds there.

We also ask whether the boundary Harnack principle forces the domain to be uniform.
The characterization of uniformity in Theorem~\ref{thm:converse} extends the corresponding result for
the Laplacian \cite[Corollary~2]{AikawaConverse}. Related potential-theoretic characterizations
of uniform domains are given in \cite[Theorems~1 and~2]{AikawaCharacterizations}. For $p>n$, the $p$-capacity density condition is automatic. The condition
cannot in general be omitted from the converse: the removal of a closed polar set may destroy uniformity without
affecting the boundary Harnack principle \cite[Section~1]{AikawaCharacterizations}. In Section~\ref{sec:example}, we
strengthen this counterexample in dimensions $n\ge3$ by constructing a nonuniform John domain that satisfies the
boundary Harnack principle for the Laplacian and admits an $H^1$-extension operator, but cannot be enlarged to a uniform
domain by adding a polar set.

\section{Geometry and a Sobolev estimate for the quotient}\label{sec:geometry}

We prepare two estimates for the proof of Theorem~\ref{thm:bhp}: a weighted Sobolev inequality for the quotient
$\varphi/h$ and an estimate for $\varphi\nabla\log h$, where $h$ is a positive $p$-harmonic function normalized at an
interior point (Lemma~\ref{lem:quotient}). After specifying the boundary condition, we use Harnack
chains to bound $h$ in terms of the boundary distance and estimate the volume of thin boundary layers.
These estimates control negative powers of $h$.

Let $D$ be an open subset of $\R^{n}$. We write $\Delta_p u=\operatorname{div}(|\nabla u|^{p-2}\nabla u)$ for the
$p$-Laplacian. A function $u\in W_{\mathrm{loc}}^{1,p}(D)$ is a weak solution to $-\Delta_p u=0$ in $D$ if
\[
\int_D |\nabla u|^{p-2}\nabla u\cdot\nabla\varphi\,dx=0
\]
for every $\varphi\in C_c^\infty(D)$. It is a weak subsolution (supersolution) to the equation if the integral is
nonpositive (nonnegative) for every nonnegative $\varphi\in C_c^\infty(D)$. A continuous weak solution to the
equation is called a $p$-harmonic function. For the basic theory of $p$-harmonic functions, including the comparison principle and the interior Harnack inequality,
we refer to \cite{HKM}.

For a closed subset $F$ of the boundary of an open set
$D$, let $W_F^{1,p}(D)$ be the closure in $W^{1,p}(D)$
of the restrictions to $D$ of functions in $C_c^\infty(\R^{n}\setminus F)$
\cite[(3.1)]{HaraHardy}.

For a ball $U$, put $F=\overline{\partial D\cap U}$. A function $f$ on $D\cap U$ has local zero Sobolev boundary values on
$\partial D\cap U$ if $\eta f\in W_F^{1,p}(D)$ for every $\eta\in C_c^\infty(U)$, with the product extended by zero to
$D\setminus U$. Multiplying the approximating functions by cutoffs in $U$ shows that this condition is equivalent to
$\eta f\in W_0^{1,p}(D)$ for every $\eta\in C_c^\infty(U)$ and holds if $f\in W_F^{1,p}(D\cap U)$.
Here $W_0^{1,p}(D)$ is the closure of $C_c^\infty(D)$ in $W^{1,p}(D)$.
For a characterization of $W_F^{1,p}(D)$ in terms of capacitary Hardy weights, see \cite[Theorem~3.1]{HaraHardy} and the weight in \eqref{eq:hardyweight}.

A positive $p$-harmonic function $u$ in $D\cap U$ has local zero Sobolev boundary values
if it is bounded on $D\cap K$ for every compact $K\subset U$ and tends to zero from within $D$
at $p$-quasievery point of $\partial D\cap U$. Indeed, fix a nonnegative $\eta\in C_c^\infty(U)$ and $k>0$.
The compact set $\partial D\cap\supp\eta\cap\overline{\{x\in D\cap U:u(x)>k\}}$ has Sobolev $p$-capacity zero.
Choose smooth cutoffs $0\le\psi_j\le1$ equal to one near this set and tending to zero in $W^{1,p}(\R^n)$.
With $\eta_j=\eta(1-\psi_j)$, the product $\eta_j(u-k)_+$ is compactly supported in $D\cap U$.
Testing with $\eta_j^p(u-k)_+$ bounds the product in $W_0^{1,p}(D)$ uniformly in $j$ and $k$,
since $u$ is bounded on $D\cap\supp\eta$ and $\eta_j\to\eta$ in $W^{1,p}(\R^n)$.
The products converge in $L^p(D)$ first to $\eta(u-k)_+$ as $j\to\infty$ and then to $\eta u$ as $k\downarrow0$.
Weak closedness gives $\eta u\in W_0^{1,p}(D)$.

For $\zeta\in\partial D$ and $0<s<\operatorname{diam}D/16$, choose $x\in D\cap B(\zeta,s/8)$ and
$y\in D\setminus\overline{B(\zeta,2s)}$, and join $x$ to $y$ by a uniform curve. At arclength $s/2$ the curve lies in
$B(\zeta,3s/4)$ and has boundary distance at least $s/(2A_2)$. Denote the point so obtained for $(\zeta,s)=(\xi,r)$ by
$a_r$.

Under the change of variables $x\mapsto(x-\xi)/r$, put $a=(a_r-\xi)/r$. We retain the notation for the rescaled domain
$D$, the boundary distance $\delta_D$, and the solutions. In these coordinates the boundary point is $0$, with
$a\in D\cap B(0,1)$ and $\delta_D(a)\ge 1/(2A_2)$.

For $x\in D\cap B(0,3)$, join $x$ to $a$ by a uniform curve of length at most $4A_1$. On its first half, at arclength
$t$ from $x$, the definition of a uniform domain and the fact that $\delta_D$ is $1$-Lipschitz give
\[
\delta_D\ge\max\{t/A_2,\delta_D(x)-t\}\ge\frac{\delta_D(x)+t}{3A_2}.
\]
On the other half use the same estimate starting at $a$, where $\delta_D(a)\ge1/(2A_2)$. Thus
\[
\int_\gamma\frac{dt}{\delta_D}\le 3A_2\Bigl(\log\bigl(1+4A_1/\delta_D(x)\bigr)+\log(1+8A_1A_2)\Bigr).
\]
Divide $\gamma$ into subarcs of quasihyperbolic length $1/8$, except possibly for the last subarc, which may be shorter.
Balls of radius one fourth of the boundary distance at the subdivision points give a chain
consisting of $N$ balls. The number $N$ satisfies
\[
N\le c A_2\Bigl(\log(2A_1A_2)+\log^+\bigl(1/\delta_D(x)\bigr)\Bigr),
\]
where $c\ge1$ is an absolute constant and $\log^+s=\max\{0,\log s\}$. Indeed, over each increment the displacement is at
most $(e^{1/8}-1)$ times the boundary distance at its starting point, since $\delta_D$ is $1$-Lipschitz. The balls
overlap, and their doubles lie in $D\cap B(0,L)$ since the curve lies in $B(0,3+4A_1)$ and $\delta_D(z)\le |z|$. For the
quasihyperbolic estimate on uniform domains see \cite{GehringOsgood}, for the estimate along curves to an interior point see
\cite[Definition~4.1 and Remark~4.2]{AikawaShanmugalingam}, and for the number of balls in a local Harnack chain see
\cite[Lemma~3.3(i)]{HaraBHP}.

For a positive solution $u$, the interior Harnack inequality \cite[Theorem~6.2]{HKM} gives $\sup_B u\le H\inf_B u$
on each ball of the chain, with the same $H=H(n,p)\ge2$. Comparing values along the chain gives
$H^{-N}\le u(x)/u(a)\le H^N$. Set $\beta=cA_2\log H$ and $H_0=(2A_1A_2)^\beta$, where $c$ is the
absolute constant in the estimate for $N$.
Thus, with $u(a)=1$, throughout $D\cap B(0,3)$ we have
\begin{equation}\label{eq:harnack-power}
H_0^{-1}\min\{1,\delta_D^\beta\}\le u\le H_0\max\{1,\delta_D^{-\beta}\}.
\end{equation}
The exponent $\beta$ is independent of $A_1$.

To control negative powers of a positive solution via \eqref{eq:harnack-power}, we estimate boundary layers.
The interior point construction gives uniform $1/(4A_2)$-porosity of $\partial D$ at scales less than one
(see \cite[Chapter~10]{KLV} for the relation between porosity and integrability of negative powers of the distance).

For the dependence on $A_2$, we use the argument in
\cite[Lemma~5]{AikawaIntegrability}, localized as in \cite[proof of Lemma~4.4]{AikawaShanmugalingam}.
For $j\ge0$, set $s_j=2^{-j}/(4A_2)$ and
\[
D_j=\{x\in D\cap B(0,3+4A_2s_j):\delta_D(x)<s_j\}.
\]
For $x\in D_{j+1}$, choose a uniform curve from $x$ to a point of $D$ at distance greater than one from $x$.
At arclength $3A_2s_j/4$ its boundary distance is at least $3s_j/4$.
Thus there is a point $y$ on this initial subarc with $\delta_D(y)=3s_j/4$, and
$B(y,s_j/8)\subset D_j\setminus D_{j+1}$.
Choose a maximal disjoint collection of these balls and enlarge each ball to radius $2A_2s_j$.
The enlarged balls cover $D_{j+1}$.
Comparing the volumes of the enlarged balls with those of the disjoint balls gives
\[
|D_{j+1}|\le (16A_2)^n|D_j\setminus D_{j+1}|.
\]
Iteration, using $D_0\subset B(0,4)$, yields $|D_j|\le C2^{-j\alpha_{\mathrm{lay}}}$ with
$\alpha_{\mathrm{lay}}=cA_2^{-n}\le1$. Since $(4A_2)^{\alpha_{\mathrm{lay}}}\le C(n)$, we obtain
\begin{equation}\label{eq:layers}
\begin{gathered}
\bigl|\{x\in D\cap B(0,3):\delta_D(x)<s\}\bigr|\le Cs^{\alpha_{\mathrm{lay}}},\\
\int_{D\cap B(0,3)}\max\{1,\delta_D^{-\alpha_{\mathrm{lay}}/2}\}\,dx\le C,
\end{gathered}
\end{equation}
where $0<s<1$ in the first inequality and the positive constants $c$ and $C$ depend only on $n$.
For $t>1$, the first inequality at $s=t^{-2/\alpha_{\mathrm{lay}}}$ bounds the measure of the superlevel set
of the integrand by $Ct^{-2}$. The layer-cake formula gives the second inequality.

Combining \eqref{eq:harnack-power} and \eqref{eq:layers} with the Sobolev inequality gives the following estimate for the quotient. We also obtain a bound for the logarithmic gradient.

\begin{lemma}\label{lem:quotient}
Let $h$ be a positive $p$-harmonic function in $D\cap B(0,L)$ with $h(a)=1$, and put $d\mu=h^p\,dx$.
Fix a Sobolev exponent $q_*>p$ for $W_0^{1,p}(B(0,2))$ depending only on $n$ and $p$.
There is $q=q(n,p,A_2)\in(p,q_*)$ such that every $\varphi\in W_0^{1,p}(D)$ whose zero extension has compact support in
$B(0,2)$ satisfies
\begin{align}
\left(\int_{D\cap B(0,2)}|\varphi/h|^q\,d\mu\right)^{p/q}
&\le C\int_{D\cap B(0,2)}|\nabla\varphi|^p\,dx, \label{eq:gain}\\
\int_{D\cap B(0,2)}|\varphi|^p|\nabla\log h|^p\,dx
&\le \left(\frac{p}{p-1}\right)^p\int_{D\cap B(0,2)}|\nabla\varphi|^p\,dx. \label{eq:log}
\end{align}
The constant $C$ in \eqref{eq:gain} can be chosen to satisfy
\[
C\le c H_0^{p(1-p/q)},
\]
where $c=c(n,p)$.
\end{lemma}
\begin{proof}
Fix $p<q_*<\infty$, depending only on $n$ and $p$, such that the Sobolev inequality holds on $W_0^{1,p}(B(0,2))$. Choose $q\in(p,q_*)$ so
that $\beta(q-p)q_*/(q_*-q)=\alpha_{\mathrm{lay}}/2$, with $\alpha_{\mathrm{lay}}$ from \eqref{eq:layers} and $\beta$
from \eqref{eq:harnack-power}. H\"{o}lder's inequality gives
\[
\begin{aligned}
\int_{D\cap B(0,2)}|\varphi/h|^q\,d\mu
&\le \left(\int_{D\cap B(0,2)}|\varphi|^{q_*}\,dx\right)^{q/q_*}\\
&\quad\times\left(\int_{D\cap B(0,2)}h^{-(q-p)q_*/(q_*-q)}\,dx\right)^{1-q/q_*}.
\end{aligned}
\]
By \eqref{eq:harnack-power} and \eqref{eq:layers}, the integral in the second factor is at most
$CH_0^{(q-p)q_*/(q_*-q)}$, with $C=C(n)$. The zero extension of $\varphi$ belongs to
$W_0^{1,p}(B(0,2))$. Apply the Sobolev inequality on that fixed ball to the first factor and raise the inequality to the
power $p/q$. This proves \eqref{eq:gain} and the bound for $C$ in Lemma~\ref{lem:quotient}.

For smooth $\varphi$ compactly supported in $D\cap B(0,2)$, test the equation for $h$ with
$|\varphi|^p/(h+\epsilon)^{p-1}$, $\epsilon>0$. Set
$J_{\epsilon}=\int_{D\cap B(0,2)}|\varphi|^p|\nabla h|^p/(h+\epsilon)^p\,dx$. Differentiation and H\"{o}lder's
inequality give
\[
(p-1)J_{\epsilon}\le p J_{\epsilon}^{(p-1)/p}
\left(\int_{D\cap B(0,2)}|\nabla\varphi|^p\,dx\right)^{1/p}.
\]
Thus $J_\epsilon\le (p/(p-1))^p\int_{D\cap B(0,2)}|\nabla\varphi|^p\,dx$, and monotone convergence gives
\eqref{eq:log} for smooth $\varphi$. For general $\varphi$, multiply its smooth approximants in $C_c^\infty(D)$ by a
cutoff in $C_c^\infty(B(0,2))$ equal to one on $\supp\varphi$. Strong $W^{1,p}$ convergence and Fatou's lemma give
\eqref{eq:log}.
\end{proof}

\section{A quotient estimate for subsolutions}

We first bound a nonnegative subsolution by a multiple of a positive solution
normalized at an interior point. The estimate will also be needed with a small positive
integrability exponent in the proof of the boundary comparison.

\begin{theorem}\label{thm:subsolution}
Let $D$, $\xi$, $r$, and $L$ be as in Theorem~\ref{thm:bhp}, and put $U=B(\xi,Lr)$. Suppose $u\ge0$ is a weak
subsolution to $-\Delta_p u=0$ in $D\cap U$ and $v>0$ is $p$-harmonic there. Assume both have local zero Sobolev boundary values
on $\partial D\cap U$. Let $a_r$ be the point chosen in Section~\ref{sec:geometry}. Then
\begin{equation}\label{eq:anchored-Lp}
\operatorname*{ess\,sup}_{D\cap B(\xi,r)}\frac{u}{v}\le
\frac{C}{v(a_r)}
\left(r^{-n}\int_{D\cap B(\xi,2r)}u^p\,dx\right)^{1/p},
\end{equation}
where $C$ depends only on $n$, $p$, $A_1$, and $A_2$.
\end{theorem}
\begin{proof}
Normalize $\xi=0$, $r=1$ as in Section~\ref{sec:geometry}, set $h=v/v(a)$, and write
$D(s)=D\cap B(0,s)$. Let $S\ge1$ be the constant in \eqref{eq:gain} from
Lemma~\ref{lem:quotient}, enlarged to one if necessary.
For $t>0$, put $w_t=(u-th)_+$ and $E_t=\{u>th\}$. Write
$\mathcal F_u=|\nabla u|^{p-2}\nabla u$ and $\mathcal F_h=|\nabla h|^{p-2}\nabla h$.
By homogeneity $th$ has flux $t^{p-1}\mathcal F_h$, and monotonicity gives
\[
M_t=(\mathcal F_u-t^{p-1}\mathcal F_h)\cdot(\nabla u-t\nabla h)\ge0 .
\]
Subtract the weak equation for $th$ from the subsolution inequality for $u$.
For $0\le\eta\le1$ smooth with compact support in $B(0,2)$, the local zero Sobolev
boundary values and truncation permit testing with $\eta^p w_t$. Thus
\begin{equation}\label{eq:weak-flux}
\int_{E_t\cap D(2)}\eta^p M_t\,dx
\le p\int_{E_t\cap D(2)}\eta^{p-1}w_t|\mathcal F_u-t^{p-1}\mathcal F_h|\,|\nabla\eta|\,dx .
\end{equation}

To pass from one level of the quotient to the next, we estimate the energy $G(k,R)=\int_{D(R)}(|\nabla w_k|^p+w_k^p)\,dx$.
Fix $1/2\le k<\ell\le1$ and $1\le s<R<2$. Put $m=(k+\ell)/2$.
The mixed products $\mathcal F_u\cdot\nabla h$ and $\mathcal F_h\cdot\nabla u$ in $M_t$ have
coefficients $-t$ and $-t^{p-1}$. At the three levels $m,\sqrt{m\ell},\ell$,
these coefficients form geometric sequences with ratios $(\ell/m)^{1/2}$
and $(\ell/m)^{(p-1)/2}$, respectively. To cancel both products, weight the
three values of $M_t$ by the coefficients of $1$, $z$, and $z^2$ in
\begin{equation}\label{eq:cancellation-polynomial}
\bigl(1-(m/\ell)^{1/2}z\bigr)\bigl(1-(m/\ell)^{(p-1)/2}z\bigr).
\end{equation}
The two ratios are roots of this polynomial. Multiplying the resulting
combination by $\ell^{p/2}$ and factoring gives
\begin{equation}\label{eq:flux-identity}
\begin{aligned}
&\ell^{p/2}M_m+m^{p/2}M_\ell
-\bigl(\sqrt{m}\,\ell^{(p-1)/2}+\sqrt{\ell}\,m^{(p-1)/2}\bigr)M_{\sqrt{m\ell}}\\
&\qquad=(\sqrt{\ell}-\sqrt{m})
\bigl(\ell^{(p-1)/2}-m^{(p-1)/2}\bigr)
\bigl(\mathcal F_u\cdot\nabla u+(m\ell)^{p/2}\mathcal F_h\cdot\nabla h\bigr).
\end{aligned}
\end{equation}
Since $1/2\le m<\ell\le1$, the mean value theorem bounds the product of the first
two factors on the right below by $c_p(\ell-m)^2$. Using $M_{\sqrt{m\ell}}\ge0$
and coercivity, we obtain
\begin{equation}\label{eq:two-flux}
|\nabla u|^p+|\nabla h|^p\le\frac{C_p}{(\ell-m)^2}(M_m+M_\ell).
\end{equation}

Put $R'=(s+R)/2$ and $G=G(k,R)$.
In the following estimates $C_*$ is independent of $S$ and may include fixed powers of $(\ell-k)^{-1}$ and $(R-s)^{-1}$.
Its remaining dependence is on $n$ and $p$. Choose a cutoff equal to one on $B(0,R')$, supported in $B(0,R)$,
with gradient bounded by $C/(R-s)$.
On $E_m$ we have $w_k\ge(m-k)h$ and $\nabla u=\nabla w_k+k\nabla h$.
Apply \eqref{eq:log} to the product of the cutoff and $w_k$ to bound the gradients of $u$ and $h$ on
$D(R')\cap E_m$. To bound the $L^p$ norm of $w_m$ on $D(R')$, apply \eqref{eq:gain} to the same product and use
H\"{o}lder's inequality on $D(R')\cap E_m$, whose measure with respect to $h^p\,dx$ is at most $(m-k)^{-p}G$.
We obtain
\[
\int_{D(R')\cap E_m}(|\nabla u|^p+|\nabla h|^p)\,dx\le C_*G,\qquad
\int_{D(R')}w_m^p\,dx\le C_*S G^{2-p/q}.
\]

Choose $0\le\eta\le1$ equal to one on $B(0,s)$, supported in $B(0,R')$,
with $|\nabla\eta|\le C/(R-s)$. For $t=m,\ell$, use \eqref{eq:weak-flux}.
Since $E_t\subset E_m$ and $w_t\le w_m$, use the gradient bounds for $u$ and $h$ and the $L^p$ bound
for $w_m$ in H\"{o}lder's inequality to obtain
\[
\begin{aligned}
\int_{D(s)\cap E_t}M_t\,dx
&\le p\int_{D(R')\cap E_t}\eta^{p-1}w_t|\mathcal F_u-t^{p-1}\mathcal F_h|\,|\nabla\eta|\,dx\\
&\le C_* S^{1/p}G^{1+1/p-1/q}.
\end{aligned}
\]
Integrate \eqref{eq:two-flux} on $D(s)\cap E_\ell$.
This bounds the integral of $|\nabla w_\ell|^p$. For the other term in $G(\ell,s)$,
the integral of $w_\ell^p$ is bounded by both $G$ and $C_*SG^{2-p/q}$.
Set $\beta_{\rm it}=(1-p/q)/p$. Taking the geometric mean with weights $1-1/p$ and $1/p$ gives
\[
G(\ell,s)\le C_* S^{1/p}G(k,R)^{1+\beta_{\rm it}}.
\]

Set $k_j=1-\frac{1}{2}(1+\beta_{\rm it})^{-j}$ and
$r_j=1+\frac{3}{4}(1+\beta_{\rm it})^{-j}$, and let $G_j=G(k_j,r_j)$.
On $E_{k_0}$ we have $k_0|\nabla h|\le u|\nabla\log h|$. Apply \eqref{eq:log}
to the product of a cutoff and $u$, and test the subsolution inequality with $\eta^p u$. Young's inequality gives
\[
\int_{D(2)}|\nabla(\eta u)|^p\,dx\le C(p)\int_{D(2)}u^p|\nabla\eta|^p\,dx.
\]
Hence $G_0\le C\int_{D(2)}u^p\,dx$.
Both gaps $k_{j+1}-k_j$ and $r_j-r_{j+1}$ are fixed multiples of
$\beta_{\rm it}(1+\beta_{\rm it})^{-j-1}$. Since $1+\beta_{\rm it}\le e^{\beta_{\rm it}}$,
the bound for $G(\ell,s)$ gives
\[
G_{j+1}\le C S^{1/p}\beta_{\rm it}^{-C}e^{C\beta_{\rm it}j}G_j^{1+\beta_{\rm it}},
\]
where $C\ge1$ depends only on $n$ and $p$.
For sufficiently large $c=c(n,p)$, if
\[
G_0\le\exp\left(-\frac{2c}{\beta_{\rm it}}
\left(1+\log S+\log\frac{1}{\beta_{\rm it}}\right)\right),
\]
then induction gives the same bound for $G_j$ multiplied by $e^{-cj}$.
When $\|u\|_{L^p(D(2))}>0$, divide $u$ by a multiple of this norm
to meet this condition. The rescaled function satisfies $u\le h$ on $D(1)$ almost
everywhere since $\int_{D(1)}(u-h)_+^p\,dx\le G_j\to0$.
Restoring the normalizations gives \eqref{eq:anchored-Lp}. In particular,
if $\widetilde C_p$ denotes the constant in that estimate, the required multiplier gives
\begin{equation}\label{eq:iterated-bound}
\log\widetilde C_p\le
\frac{C(n,p)}{\beta_{\rm it}}\left(1+\log S+\log\frac{1}{\beta_{\rm it}}\right).
\end{equation}
\end{proof}

\begin{corollary}\label{cor:small-exponent}
Let $u$, $v$, and $a_r$ be as in Theorem~\ref{thm:subsolution}. For every $0<p_0<p$,
\begin{equation}\label{eq:anchored-small}
\operatorname*{ess\,sup}_{D\cap B(\xi,r)}\frac{u}{v}
\le \frac{\widetilde{C}_{p_0}}{v(a_r)}
\left(r^{-n}\int_{D\cap B(\xi,2r)}u^{p_0}\,dx\right)^{1/p_0}.
\end{equation}
If $\widetilde{C}_p\ge1$ is the constant in \eqref{eq:anchored-Lp}, then
$\log \widetilde{C}_{p_0}\le \log \widetilde{C}_p+c\log H_0+(c/p_0)(1+\log(p/p_0))$,
where $c=c(n,p)$.
\end{corollary}
\begin{proof}
Normalize $\xi=0$, $r=1$, and $v(a)=1$. Testing with
$\varphi\min\{u/k,1\}$ for $k>0$ and $0\le\varphi\in C_c^\infty(B(0,L))$
and letting $k\downarrow0$ shows that the zero extension is a subsolution.
The interpolation argument of
\cite[proof of Theorem~4.1, pp.~75--76]{HanLin} applied to \cite[(3.42)]{HKM} gives
\[
\|u\|_{L^\infty(B(0,3/2))}
\le (cp/p_0)^{c/p_0}\|u\|_{L^{p_0}(B(0,2))}.
\]
Indeed, the gaps $\tfrac{p_0}{4p}(1-p_0/(2p))^j$ in the radius iteration
give the factor
\[
\prod_{j\ge0}[c(\tfrac{p_0}{4p}(1-p_0/(2p))^j)^{-n/p}]^{(1-p_0/p)^j}
\le(cp/p_0)^{c/p_0}.
\]

For $x\in D\cap B(0,1)$ with $\delta_D(x)\ge1/8$, \eqref{eq:harnack-power}
gives $1/v(x)\le H_0 8^\beta$. For $\delta_D(x)<1/8$, apply
\eqref{eq:anchored-Lp} at a nearest boundary point with radius $1/8$.
The ball of integration lies in $B(0,3/2)$, and the point chosen at scale $1/8$ as in
Section~\ref{sec:geometry} has boundary distance at least $1/(16A_2)$. Hence \eqref{eq:harnack-power} and
$H_0=(2A_1A_2)^\beta$ give
$\operatorname*{ess\,sup}_{D\cap B(0,1)}u/v\le c \widetilde{C}_p H_0^c\|u\|_{L^\infty(B(0,3/2))}$.
Combining the estimates and rescaling proves the claim.
\end{proof}

\section{Proof of Theorem~\ref{thm:bhp}}\label{sec:finish}
\begin{proof}[Proof of Theorem~\ref{thm:bhp}]
Normalize as in Section~\ref{sec:geometry} so that $\xi=0$, $r=1$, and $u(a)=1$. Set $p_0=\tfrac{1}{2}\min\{p,\alpha_{\mathrm{lay}}/\beta\}$. The bounds
in \eqref{eq:harnack-power} and \eqref{eq:layers} give
\[
\int_{D\cap B(0,3)}u^{p_0}\,dx\le c H_0^{p_0},
\]
where $c=c(n)$. Apply Corollary~\ref{cor:small-exponent} with this
choice of $p_0$. By continuity, \eqref{eq:anchored-small} holds pointwise
for the two positive solutions. Combining the integral bound with \eqref{eq:anchored-small} and restoring the normalization gives
\[
\frac{u(x)}{v(x)}\le \widetilde{C}_{p_0}H_0c^{1/p_0}\frac{u(a)}{v(a)}
\]
for $x\in D\cap B(0,1)$. Interchanging $u$ and $v$ at $y$ gives \eqref{eq:bhp} with constant
\[
C=\widetilde{C}_{p_0}^{\,2}H_0^2c^{2/p_0}.
\]

Let $S\ge1$ be the Sobolev constant from Lemma~\ref{lem:quotient}, enlarged to one if needed.
The bound in Lemma~\ref{lem:quotient} gives
\[
\log S\le c\bigl(1+(1-p/q)\log H_0\bigr),
\]
where here and below $c$ depends only on $n$ and $p$.
Using $1-p/q=p\beta_{\rm it}$ and
$\beta_{\rm it}\asymp p_0\asymp\alpha_{\mathrm{lay}}/\beta$ in
\eqref{eq:iterated-bound} and Corollary~\ref{cor:small-exponent}, we obtain
\[
\log C\le c\left(1+\log H_0+
\frac{\beta}{\alpha_{\mathrm{lay}}}\log\left(2+\frac{\beta}{\alpha_{\mathrm{lay}}}\right)\right).
\]
Substituting $H_0=(2A_1A_2)^\beta$, $\beta\asymp A_2$, and
$\alpha_{\mathrm{lay}}^{-1}\asymp A_2^n$ gives the stated bound.
\end{proof}

We also obtain a bound in terms of the $L^p$ norm of the quotient. Let $u$ and $v$ be as in
Theorem~\ref{thm:subsolution}. Take $p_0$ as in the proof of Theorem~\ref{thm:bhp} and
choose $p_1$ by $1/p_1=1/p+1/p_0$. Applying H\"{o}lder's inequality to
$u^{p_1}=(u/v)^{p_1} v^{p_1}$ on $D\cap B(\xi,2r)$ gives
\[
\begin{aligned}
\left(r^{-n}\int_{D\cap B(\xi,2r)}u^{p_1}\,dx\right)^{1/p_1}
&\le \left(r^{-n}\int_{D\cap B(\xi,2r)}(u/v)^p\,dx\right)^{1/p}\\
&\quad\times \left(r^{-n}\int_{D\cap B(\xi,2r)}v^{p_0}\,dx\right)^{1/p_0}.
\end{aligned}
\]
By \eqref{eq:harnack-power} and \eqref{eq:layers}, the last factor is
at most $H_0c^{1/p_0}v(a_r)$.
Thus Corollary~\ref{cor:small-exponent} with exponent $p_1$ gives
\begin{equation}\label{eq:ratio-Lp}
\operatorname*{ess\,sup}_{D\cap B(\xi,r)}\frac{u}{v}\le C\left(r^{-n}\int_{D\cap B(\xi,2r)}(u/v)^p\,dx\right)^{1/p}.
\end{equation}

For a nonnegative $p$-harmonic function $u$ in $D\cap B(\xi,Lr)$ with local zero Sobolev
boundary values on $\partial D\cap B(\xi,Lr)$, write $\widetilde u$ for its zero extension.
The subsolution test in the proof of Corollary~\ref{cor:small-exponent} shows that
$\mu_u=\Delta_p\widetilde u$ is a nonnegative Radon measure supported on $\partial D\cap B(\xi,Lr)$.

\begin{corollary}\label{cor:riesz-comparison}
Let $u$ and $v$ satisfy the hypotheses of Theorem~\ref{thm:bhp}, and let $a_r$ be the point
chosen in Section~\ref{sec:geometry}. With the same $C$ as in \eqref{eq:bhp},
\[
C^{-(p-1)}\left(\frac{u(a_r)}{v(a_r)}\right)^{p-1}\mu_v
\le \mu_u
\le C^{p-1}\left(\frac{u(a_r)}{v(a_r)}\right)^{p-1}\mu_v
\qquad\text{on }\partial D\cap B(\xi,r).
\]
\end{corollary}
\begin{proof}
Suppose $u\le w$ in $D\cap B(\xi,r)$ for two such functions. For nonnegative
$\eta\in C_c^\infty(B(\xi,r))$, test the difference of their equations with
$\eta\min\{(w-u)/\epsilon,1\}$. The local zero Sobolev boundary values make this
test admissible. Monotonicity makes the term containing the gradient of the truncation
nonnegative. Since $\nabla w=\nabla u$ almost everywhere on $\{w=u\}$, dominated convergence
as $\epsilon\downarrow0$ gives
\[
\int_{B(\xi,r)}\eta\,d(\mu_w-\mu_u)
=-\int_{D\cap B(\xi,r)}
\bigl(|\nabla w|^{p-2}\nabla w-|\nabla u|^{p-2}\nabla u\bigr)\cdot\nabla\eta\,dx
\ge0.
\]
Apply this order property to the upper and lower multiples of $v$ given by
\eqref{eq:bhp} with $y=a_r$. The identity $\mu_{tv}=t^{p-1}\mu_v$ for $t>0$
gives the claimed bounds.
\end{proof}

\section{Extensions of Theorem~\ref{thm:bhp}}\label{sec:absorption}

We extend the iteration of Theorem~\ref{thm:subsolution} to homogeneous monotone operators with admissible weights
and to equations with potentials or mixed Dirichlet--Robin boundary conditions.

\subsection{Homogeneous monotone operators with admissible weights}

Let $1<p<\infty$ and let $\omega$ be a positive locally integrable weight on $\R^{n}$.
Set $d\nu=\omega\,dx$. The weight $\omega$ is called $p$-admissible if $\nu$ is doubling
and supports a $(1,p)$-Poincar\'{e} inequality \cite[Corollary~20.9]{HKM}.
More precisely, there are constants $C_d\ge1$, $C_P>0$, and $L_P\ge1$ such that
\[
\nu(2B)\le C_d\nu(B),\qquad
\frac{1}{\nu(B)}\int_B |f-f_B|\,d\nu
\le C_P s\left(\frac{1}{\nu(L_P B)}\int_{L_P B}|\nabla f|^p\,d\nu\right)^{1/p}
\]
for every ball $B=B(x,s)$ in $\R^{n}$ and every bounded locally Lipschitz function $f$ on $L_P B$,
where $f_B=\nu(B)^{-1}\int_B f\,d\nu$ and $L_P B=B(x,L_P s)$.
By \cite[Theorem~20.5]{HKM}, there are $q_*>p$ and $C>0$, depending only on $n$, $p$, $C_d$, $C_P$, and $L_P$, such that
\begin{equation}\label{eq:weighted-sobolev}
\left(\frac{1}{\nu(B)}\int_B |f|^{q_*}\,d\nu\right)^{1/q_*}
\le Cs\left(\frac{1}{\nu(B)}\int_B |\nabla f|^p\,d\nu\right)^{1/p}
\end{equation}
for every ball $B=B(x,s)$ in $\R^{n}$ and every $f\in C_c^\infty(B)$.

Let $D$, $\xi$, $r$, and $L$ be as in Theorem~\ref{thm:bhp}, and set
$U=B(\xi,Lr)$.
For weighted Sobolev spaces, we use the notation $H^{1,p}(D;\nu)$.
Write $H_0^{1,p}(D;\nu)$ for the closure of $C_c^\infty(D)$ in this space.

For almost every $x$, let $\mathcal A_x\subset\R^n\times\R^n$ be a graph.
For any two pairs $(X^{(i)},\mathcal F_i)\in\mathcal A_x$, $i=1,2$, and any $t>0$, assume that
\begin{gather*}
(\mathcal F_1-\mathcal F_2)\cdot(X^{(1)}-X^{(2)})\ge0,\qquad (tX^{(1)},t^{p-1}\mathcal F_1)\in\mathcal A_x,\\
\mathcal F_1\cdot X^{(1)}\ge\lambda |X^{(1)}|^p,\qquad |\mathcal F_1|\le\Lambda |X^{(1)}|^{p-1},
\end{gather*}
where $0<\lambda\le\Lambda$. We consider the equation
\begin{equation}\label{eq:weighted}
-\operatorname{div}(\omega \mathcal F_u)=0,\qquad (\nabla u,\mathcal F_u)\in\mathcal A_x.
\end{equation}
A weak solution $u$ belongs to $H^{1,p}_{\rm loc}(D\cap U;\nu)$ and has a measurable
flux $\mathcal F_u$ satisfying the graph condition almost everywhere and
$\int_{D\cap U} \mathcal F_u\cdot\nabla\varphi\,d\nu=0$ for all $\varphi\in C_c^\infty(D\cap U)$.
For a weak subsolution, the integral is nonpositive for all nonnegative $\varphi$.

\begin{theorem}\label{thm:convex-weighted-bhp}
Suppose $\omega$ is $p$-admissible. Let $u\ge0$ be a weak subsolution and $v>0$ a weak
solution to \eqref{eq:weighted}. Suppose that for every $\eta\in C_c^\infty(U)$,
the functions $\eta u$ and $\eta v$, extended by zero outside $U$, belong to
$H_0^{1,p}(D;\nu)$. For the point $a_r$ of Theorem~\ref{thm:subsolution},
\begin{equation}\label{eq:weighted-anchored}
\operatorname*{ess\,sup}_{D\cap B(\xi,r)}\frac{u}{v}
\le\frac{C}{v(a_r)}
\left(\frac{1}{\nu(B(\xi,2r))}
\int_{D\cap B(\xi,2r)}u^p\,d\nu\right)^{1/p}.
\end{equation}
If $u$ is also a positive weak solution, their continuous representatives satisfy
\eqref{eq:bhp}. The constants depend only on $n$, $p$, $A_1$, $A_2$, $\Lambda/\lambda$, and
the $p$-admissibility constants of $\omega$.
\end{theorem}
\begin{proof}
Normalize as in Section~\ref{sec:geometry}, with $\nu(\xi+r\,\cdot)/\nu(B(\xi,2r))$ in place of $\nu$.
Homogeneity preserves the graph conditions under rescaling of the gradient and flux.
Write $D(s)=D\cap B(0,s)$ and $h=v/v(a)$, where $a$ is the rescaled point $a_r$.
The truncation and logarithmic tests in \cite[(3.42), (3.45), and Theorems~3.51
and~6.6]{HKM} give the interior Harnack inequality and continuity, since the
selected flux satisfies the required growth and coercivity bounds.

The weighted Harnack inequality gives \eqref{eq:harnack-power} by the same chain argument.
In the covering argument for \eqref{eq:layers}, doubling gives
$\nu(D_{j+1})\le C\nu(D_j\setminus D_{j+1})$. Doubling and the normalization $\nu(B(0,2))=1$ also bound $\nu(D_0)$.
Thus \eqref{eq:layers} holds with $\nu$ in place of Lebesgue measure, with a possibly different exponent
$\alpha_{\mathrm{lay}}>0$. The exponent and the constant depend only on $A_2$ and the doubling constant of $\nu$.

Combining the weighted forms of \eqref{eq:harnack-power} and \eqref{eq:layers} with
\eqref{eq:weighted-sobolev} as in the proof of Lemma~\ref{lem:quotient}, we obtain \eqref{eq:gain} with
$d\mu=h^p\,d\nu$ and $d\nu$ in place of $dx$. Here $q$ is chosen using the weighted $q_*$, $\beta$, and
$\alpha_{\mathrm{lay}}$.
The logarithmic test in Lemma~\ref{lem:quotient} gives the weighted form of
\eqref{eq:log} with constant $(p\Lambda/((p-1)\lambda))^p$.
Weighted Sobolev density and Fatou's lemma extend these estimates to products of cutoffs
and functions with local zero Sobolev boundary values.

We now apply the iteration in the proof of Theorem~\ref{thm:subsolution} with $d\nu$
in place of $dx$. Homogeneity and monotonicity give $M_t\ge0$. The local zero boundary
values permit testing with $\eta^p(u-th)_+$ by weighted Sobolev approximation, giving the weighted
form of \eqref{eq:weak-flux}. Identity \eqref{eq:flux-identity} applies to the selected fluxes.
Coercivity introduces a factor $1/\lambda$ in \eqref{eq:two-flux}, and
the growth bound introduces a factor $\Lambda$ in estimating the cutoff term.
Testing with $\eta^p u$ gives the initial cutoff estimate. The weighted forms of
\eqref{eq:gain} and \eqref{eq:log} therefore give the same recurrence, proving
\eqref{eq:weighted-anchored} after restoring the scale.

For positive solutions, the zero extension and the flux extended by zero satisfy the
subsolution inequality on $B(0,L)$ by testing with $\varphi\min\{u/\varepsilon,1\}$ as in the proof of
Corollary~\ref{cor:small-exponent}. The weighted upper Caccioppoli estimate and \eqref{eq:weighted-sobolev} give
local boundedness up to the boundary, including the estimate from $L^{p_0}(D(3);\nu)$
to $L^\infty(D(2))$ for every $p_0>0$ by the interpolation in that corollary.
After normalizing $u(a)=1$, \eqref{eq:harnack-power} and \eqref{eq:layers} bound
$\int_{D(3)}u^{p_0}\,d\nu$ for $0<p_0<\alpha_{\rm lay}/\beta$.
Applying \eqref{eq:weighted-anchored} in both orders gives \eqref{eq:bhp} by continuity.
\end{proof}

Suppose $\Phi(x,\cdot)$ is convex and positively $p$-homogeneous, with
\[
\lambda_{\rm gr}|X|^p\le\Phi(x,X)\le\Lambda_{\rm gr}|X|^p.
\]
The graph of $\partial_X\Phi$ is monotone, and scaling a subgradient at $X$ by $t^{p-1}$
gives a subgradient at $tX$ for $t>0$. For $\mathcal F\in\partial_X\Phi(x,X)$, the subgradient
inequality along the ray through $X$ gives $\mathcal F\cdot X=p\Phi(x,X)$.
For $X\ne0$ and every unit vector $e$, the same inequality gives
$|X|\mathcal F\cdot e\le\Phi(x,X+|X|e)\le 2^p\Lambda_{\rm gr}|X|^p$.
At $X=0$ the upper bound on $\Phi$ gives $\partial_X\Phi(x,0)=\{0\}$.
Thus the graph satisfies the structure conditions of Theorem~\ref{thm:convex-weighted-bhp} with
$\lambda=p\lambda_{\rm gr}$ and $\Lambda=2^p\Lambda_{\rm gr}$.

\begin{example}[$p$-Laplace equations with matrix coefficients]
Let $\mathbf A(x)$ be a measurable symmetric matrix with
$0<\lambda_{\mathbf A}\le\Lambda_{\mathbf A}$ and
$\lambda_{\mathbf A} I\le\mathbf A(x)\le\Lambda_{\mathbf A} I$.
Consider the equation
\[
-\operatorname{div}\bigl(\omega(x)
(\mathbf A(x)\nabla u\cdot\nabla u)^{(p-2)/2}\mathbf A(x)\nabla u\bigr)=0,
\]
where the flux is set to zero when $\nabla u=0$. The flux without the weight
is the $X$-gradient of the convex energy
\[
\Phi(x,X)=\frac{1}{p}(\mathbf A(x)X\cdot X)^{p/2}.
\]
The ellipticity bounds give
$\lambda_{\mathbf A}^{p/2}|X|^p/p\le\Phi(x,X)\le\Lambda_{\mathbf A}^{p/2}|X|^p/p$,
so Theorem~\ref{thm:convex-weighted-bhp} applies.
Taking $\mathbf A=I$ gives the weighted $p$-Laplace equation.
\end{example}

\begin{example}[Periodic homogenization]
Let $Y=(0,1)^n$, and let $\Phi(y,X)$ be measurable and $Y$-periodic in $y$,
convex and positively $p$-homogeneous in $X$, and satisfy the preceding growth bounds.
The homogenized density for $\Phi(x/\varepsilon,X)$ is given by the cell formula
\cite[Section~14.3.1]{BraidesDefranceschi}
\[
\Phi_{\rm hom}(X)=\inf_{\psi\in W_{\rm per}^{1,p}(Y)}
\int_Y\Phi(y,X+\nabla\psi)\,dy,
\]
where $W_{\rm per}^{1,p}(Y)$ consists of the restrictions to $Y$ of periodic
$W_{\rm loc}^{1,p}(\R^n)$ functions.
Convex combinations and positive rescaling of the correctors give convexity and positive
$p$-homogeneity of $\Phi_{\rm hom}$. Jensen's inequality and the zero corrector give the
lower and upper growth bounds, respectively, with the same constants.

For either density, a minimizer on $D\cap U$ under $W_0^{1,p}(D\cap U)$ variations
has a flux in the pointwise subdifferential with zero distributional divergence,
by the subdifferential formula for convex integral functionals and the chain rule
for composition with the gradient \cite{RockafellarIntegrals}.
Thus Theorem~\ref{thm:convex-weighted-bhp} with $\omega=1$ gives the same boundary Harnack
constant for positive minimizers satisfying its local zero Sobolev boundary condition,
uniformly in $\varepsilon>0$ and for the homogenized energy.
\end{example}

\begin{example}[Failure without homogeneity]
Boundary comparison can fail for a uniformly convex energy of quadratic growth on a planar half-disk.
Take $p=2$, $\omega=1$, and $D=B(0,1/64)\cap\{x_2>0\}$. In polar coordinates $(\varrho,\vartheta)$,
let $\mathsf K$ be the matrix with eigenvalues $8$ and $2$ in the radial and angular directions, respectively.
Choose a smooth convex function $\chi$ with $\chi(t)=0$ for $t\le8$ and $\chi'(t)=1$ for $t\ge10$,
and set
\[
\Phi(x,X)=|X|^2+\chi\bigl(X\cdot(\mathsf K-I)X\bigr).
\]
The $X$-Hessian of $\Phi$ is bounded below by $2I$ by convexity. It is uniformly bounded above because
$0\le\chi'\le1$ and the term containing $\chi''$ is supported where $|X|^2\le10$, by $\mathsf K-I\ge I$.
Thus $\nabla_X\Phi$ satisfies the growth, coercivity, and monotonicity conditions of
Theorem~\ref{thm:convex-weighted-bhp}. It equals $2X$ near zero and $2\mathsf K X$ for large $|X|$,
so it fails to be homogeneous.

Set $u=x_2$ and $v=\varrho^{1/2}\sin\vartheta$. Since $|\nabla u|=1$ and $\mathsf K-I\le7I$, the flux
of $u$ is $2\nabla u$. Since $|\nabla v|^2\ge1/(4\varrho)>16$ and $\mathsf K-I\ge I$, the flux of $v$ is
$2\mathsf K\nabla v$. The latter has zero divergence because
\[
\operatorname{div}(\mathsf K\nabla v)
=8\varrho^{-1}\partial_\varrho(\varrho\partial_\varrho v)+2\varrho^{-2}\partial_\vartheta^2 v=0.
\]
Thus $u$ and $v$ solve the same equation. Both belong to $W^{1,2}(D)$, since $|\nabla v|^2\le1/\varrho$,
and have zero trace on the flat boundary. Their ratio $v/u=\varrho^{-1/2}$ is unbounded near the origin,
so \eqref{eq:bhp} fails.
\end{example}

\subsection{Potentials}

We consider positive solutions to
\begin{equation}\label{eq:absorption}
-\Delta_p u+Qu^{p-1}=0.
\end{equation}
Quotient tests cancel the potential term, and the Picone identity turns coercivity of the energy into a gradient estimate.

\begin{theorem}\label{thm:potential}
Let $D$, $\xi$, $r$, and $L$ be as in Theorem~\ref{thm:bhp}, and put $U=B(\xi,Lr)$.
Suppose that $Q$ is measurable, $|Q|\le C_Q\delta_D^{-p}$, and
\begin{equation}\label{eq:negative-form}
\begin{aligned}
\int_{D\cap U}Q_+|\varphi|^p\,dx &\le C_+\int_{D\cap U}|\nabla\varphi|^p\,dx,\\
\int_{D\cap U}(|\nabla\varphi|^p+Q|\varphi|^p)\,dx &\ge \kappa\int_{D\cap U}|\nabla\varphi|^p\,dx
\end{aligned}
\end{equation}
for some $C_+\ge0$, $0<\kappa\le1$, and every $\varphi\in C_c^\infty(D\cap U)$, where $Q_+=\max\{Q,0\}$.
Let $u$ and $v$ be positive weak solutions to \eqref{eq:absorption} in
$D\cap U$ with local zero Sobolev boundary values on $\partial D\cap U$.
Then \eqref{eq:bhp} and \eqref{eq:ratio-Lp} hold with constants depending only on $n$, $p$,
$A_1$, $A_2$, $C_Q$, $C_+$, and $\kappa$.
\end{theorem}

For $Q\ge0$, the coercivity bound holds with $\kappa=1$. For $Q\le0$, the first bound holds with $C_+=0$,
and the second bounds $\int_{D\cap U}|Q||\varphi|^p\,dx$ by $(1-\kappa)\int_{D\cap U}|\nabla\varphi|^p\,dx$.
\begin{proof}
The change of variables in Section~\ref{sec:geometry}, with $Q$ replaced by $r^p Q(\xi+r\,\cdot)$, preserves the pointwise bound and \eqref{eq:negative-form}. On the doubles of the balls $B(z,\rho)$ of the Harnack chain, $\delta_D$ is comparable to $\rho$. Rescaling each doubled ball to $B(0,2)$ gives a potential
$\rho^p Q(z+\rho\,\cdot)$ bounded in absolute value by $C(p)C_Q$.
In Serrin's structure conditions, the only nonzero lower-order coefficient is the
absolute value of this rescaled potential. The interior Harnack inequalities
\cite[Theorems~5, 6, and~9]{SerrinLocal} for $p<n$, $p=n$, and $p>n$, respectively,
therefore give a uniform Harnack bound on the unit ball by a fixed finite chain
of smaller balls. This gives \eqref{eq:harnack-power} with $H=H(n,p,C_Q)$. Consequently, \eqref{eq:gain} holds with $q=q(n,p,A_2,C_Q)$ and a constant that may also depend on $A_1$.

Since $|Q|=2Q_+-Q$, the two bounds in \eqref{eq:negative-form} give
\[
\int_{D\cap U}|Q||\varphi|^p\,dx\le(2C_++1-\kappa)\int_{D\cap U}|\nabla\varphi|^p\,dx.
\]
By density this estimate and \eqref{eq:negative-form} extend to the local zero boundary tests.
For $z=u$ or $z=h=v/v(a)$, the logarithmic test of Lemma~\ref{lem:quotient} contributes
\[
\int_{D\cap U}Q\left(\frac{z}{z+\epsilon}\right)^{p-1}|\varphi|^p\,dx
\le C_+\int_{D\cap U}|\nabla\varphi|^p\,dx.
\]
Young's inequality and monotone convergence as $\epsilon\downarrow0$ therefore give the logarithmic gradient estimate \eqref{eq:log} on balls compactly contained in $U$ with a constant depending only on $p$ and $C_+$.

For a nonnegative $f\in W_0^{1,p}(D)$ supported in a compact subset of $U$,
define the Picone integrand by
\[
\mathcal P(f,u)
=|\nabla f|^p+(p-1)|f\nabla\log u|^p-pf^{p-1}|\nabla\log u|^{p-2}\nabla\log u\cdot\nabla f.
\]
The vector inequality in \cite[(2.19)]{PTT} gives
\begin{equation}\label{eq:picone-bounds}
\mathcal P(f,u)\asymp
\bigl(f|\nabla\log u|+|\nabla f-f\nabla\log u|\bigr)^{p-2}
|\nabla f-f\nabla\log u|^2 ,
\end{equation}
with constants depending only on $p$. The right-hand side is zero where
$\nabla f=f\nabla\log u$.
For smooth nonnegative $f$ compactly supported in $D\cap U$, the Picone identity
\cite{AllegrettoHuang} gives
\[
\mathcal P(f,u)=|\nabla f|^p-|\nabla u|^{p-2}\nabla u\cdot\nabla(f^p/u^{p-1}).
\]
Testing the equation for $u$ with $f^p/u^{p-1}$ and using \eqref{eq:negative-form} yields
\begin{equation}\label{eq:negative-picone}
\int_{D\cap U}\mathcal{P}(f,u)\,dx
=\int_{D\cap U}(|\nabla f|^p+Q f^p)\,dx
\ge\kappa\int_{D\cap U}|\nabla f|^p\,dx .
\end{equation}
Approximation in $W_0^{1,p}(D)$ gives the
stated identity since \eqref{eq:log} controls $f\nabla\log u$ in $L^p(D\cap U)$
and \eqref{eq:negative-form} controls $f$ in $L^p(D\cap U,|Q|\,dx)$.
The identity also holds with $h$ in place of $u$. Take $f=\eta u$, where $0\le\eta\le1$ is a smooth cutoff in $U$.
Then $\nabla f-f\nabla\log u=u\nabla\eta$. For $1<p\le2$,
\eqref{eq:picone-bounds} bounds $\mathcal{P}(\eta u,u)$ by $C u^p|\nabla\eta|^p$.
For $p>2$, use $\eta|\nabla u|\le |\nabla(\eta u)|+u|\nabla\eta|$ in
\eqref{eq:picone-bounds} and apply Young's inequality in \eqref{eq:negative-picone}.
Thus
\begin{equation}\label{eq:negative-cutoff}
\int_{D\cap U}|\nabla(\eta u)|^p\,dx
\le C\int_{D\cap U}u^p|\nabla\eta|^p\,dx .
\end{equation}

Use $k,\ell,s,R,R',w_t,E_t$ and $G=G(k,R)$ as in the proof of
Theorem~\ref{thm:subsolution}. Put $w=w_\ell$, $X=u\nabla\log h$ and $Y=\nabla u-X$.
The Sobolev and logarithmic estimates used in that proof give
\[
\int_{E_\ell\cap D(R')} w^p\,dx\le C_*G^{2-p/q},\qquad
\int_{E_\ell\cap D(R')} (|X|+|Y|)^p\,dx\le C_*G .
\]
Indeed, $w\le w_{(k+\ell)/2}$, and on $E_\ell$ we have
$u\le\ell w_k/(\ell-k)$ and $\nabla u=\nabla w_k+k\nabla h$.
As before, $C_*$ may absorb fixed powers of $(R-s)^{-1}$ and $(\ell-k)^{-1}$.

Choose $\eta=1$ on $B(0,s)$, supported in $B(0,R')$, with $0\le\eta\le1$ and
$|\nabla\eta|\le C/(R-s)$. Test the equations for $u$ and $h$ with
$\eta^p w$ and $\eta^p w(u/h)^{p-1}$, respectively. For the latter test first truncate
$u/h$ at $N>\ell$. The truncated product is Lipschitz in $(u,h)$ and preserves the
zero boundary values. Since $\nabla(u/h)=Y/h$ and $w\le u$ on $E_\ell$, the gradient
terms are dominated by $C(|X|+|Y|)^p+Cw^p|\nabla\eta|^p$, and the potential term
by $|Q|(\eta u)^p$. Thus the preceding estimates and \eqref{eq:negative-form} permit
passage to the limit. Subtracting the two tested equations cancels the potential term.
The coefficient of $\eta^p$ on the left satisfies
\[
\begin{aligned}
&\left(1-\frac{w}{u}\right)
\bigl(|X+Y|^{p-2}(X+Y)-|X|^{p-2}X\bigr)\cdot Y
+\frac{w}{u}\mathcal P(u,h)\\
&\qquad\ge \frac{1}{p}\mathcal P(u,h)
\end{aligned}
\]
because convexity gives $|X+Y|^p-|X|^p\le p|X+Y|^{p-2}(X+Y)\cdot Y$
and $\mathcal P(u,h)=|X+Y|^p-|X|^p-p|X|^{p-2}X\cdot Y$.
H\"{o}lder's inequality on the cutoff term therefore gives
\[
\begin{aligned}
\int_{E_\ell\cap D(R')}\eta^p\mathcal P(u,h)\,dx
&\le C_p\int_{E_\ell\cap D(R')} \eta^{p-1}w|\nabla\eta|(|X|+|Y|)^{p-1}\,dx\\
&\le C_*G^{1+(1-p/q)/p}.
\end{aligned}
\]

To bound $G(\ell,s)$, apply \eqref{eq:negative-picone} with $f=\eta w$ and with $h$ in place of $u$.
The difference $\nabla(\eta w)-\eta w\nabla\log h$ equals $\eta Y+w\nabla\eta$ on $E_\ell$ and vanishes
almost everywhere outside $E_\ell$.
For $p\ge2$, \eqref{eq:picone-bounds} and $w|\nabla\log h|\le |X|$ bound
$\mathcal P(\eta w,h)$ by a constant times
\[
\eta^p\mathcal P(u,h)+|w\nabla\eta|^p+
(\eta |X|)^{p-2}|w\nabla\eta|^2 .
\]
H\"{o}lder's inequality and the $L^p$ bounds for $w$ and $|X|+|Y|$ give an integral bound
of $C_*G^{1+2(1-p/q)/p}$ for the mixed term.
For $1<p<2$, the upper bound is $C(|\eta Y|^p+|w\nabla\eta|^p)$.
By the lower bound in \eqref{eq:picone-bounds} and H\"{o}lder's inequality,
we obtain
\[
\begin{aligned}
\int_{E_\ell\cap D(R')}|\eta Y|^p\,dx
&\le C\left(\int_{E_\ell\cap D(R')}\eta^p\mathcal P(u,h)\,dx\right)^{p/2}\\
&\quad\times\left(\int_{E_\ell\cap D(R')}(|X|+|Y|)^p\,dx\right)^{1-p/2}.
\end{aligned}
\]
Including the $L^p$ term gives, whenever $G(k,R)\le1$,
\[
G(\ell,s)\le C_*G(k,R)^{1+(1-p/q)/\max\{p,2\}} .
\]
The cutoff bound \eqref{eq:negative-cutoff} and \eqref{eq:log} give the same initial energy bound
as in the proof of Theorem~\ref{thm:subsolution}. Iterating the recurrence as in that proof gives
\eqref{eq:anchored-Lp}.

For $3/2\le s_1<s_2\le2$, apply the Sobolev
inequality to the zero extension of $\eta u$, with $\eta=1$ on $B(0,s_1)$,
$\supp\eta\subset B(0,s_2)$, and $|\nabla\eta|\le C/(s_2-s_1)$. By
\eqref{eq:negative-cutoff}, for some $q_*>p$,
\begin{equation}\label{eq:nested-higher}
\|u\|_{L^{q_*}(D\cap B(0,s_1))}\le C(s_2-s_1)^{-1}\|u\|_{L^p(D\cap B(0,s_2))}.
\end{equation}
For every $0<p_0<p$, interpolation in \eqref{eq:nested-higher} and
iteration as in the proof of Corollary~\ref{cor:small-exponent} give
$\|u\|_{L^p(D\cap B(0,3/2))}\le C\|u\|_{L^{p_0}(D\cap B(0,2))}$, where $C$ also depends on $p_0$.

In the localization argument of Corollary~\ref{cor:small-exponent}, use the resulting $L^p$ estimate on $D\cap B(0,3/2)$ instead of the $L^\infty$ estimate. If $\delta_D(x)\ge1/8$, the interior Harnack inequality on $B(x,1/16)$ gives the required pointwise estimate for $u(x)$. Otherwise apply the $L^p$ quotient estimate just proved on the smaller boundary ball, where
\eqref{eq:negative-form} holds with the same constants by restriction. Thus \eqref{eq:anchored-small} holds.
Combining \eqref{eq:anchored-small} with \eqref{eq:harnack-power} and \eqref{eq:layers}
bounds $u/v$ by a constant times $u(a)/v(a)$ on $D\cap B(0,1)$, as in Section~\ref{sec:finish}.
Applying the same bound with $u$ and $v$ interchanged and restoring the scale gives \eqref{eq:bhp}.
For \eqref{eq:ratio-Lp}, choose $p_0=\frac{1}{2}\min\{p,\alpha_{\mathrm{lay}}/\beta\}$ using the exponent
$\beta$ in \eqref{eq:harnack-power} for the present equation. Set $1/p_1=1/p+1/p_0$ and apply
\eqref{eq:anchored-small} with exponent $p_1$. H\"{o}lder's inequality for $u=(u/v)v$ and the $L^{p_0}$ bound for
$v$ from \eqref{eq:harnack-power} and \eqref{eq:layers} give \eqref{eq:ratio-Lp}, as in Section~\ref{sec:finish}.
\end{proof}

Fix a closed set $F\subset\R^{n}$. For $s>0$, let $\SobCap$ be the whole-space Sobolev capacity with energy
$\int_{\R^{n}}(|\nabla\varphi|^p+s^{-p}|\varphi|^p)\,dx$. Following \cite[(2.2)]{HaraHardy}, define the capacity ratio and the capacitary Hardy weight for $x\in\R^{n}$ by
\begin{equation}\label{eq:hardyweight}
\begin{aligned}
\Theta_{F,p}(x,s)&=\frac{\SobCap(F\cap B(x,s))}{\SobCap(B(x,s))},\\
V_{F,p}(x)&=p\int_0^\infty\Theta_{F,p}(x,s)^{p/(p-1)}
\frac{ds}{s^{p+1}} .
\end{aligned}
\end{equation}

On a bounded $W^{1,p}$-extension domain, the characterization in \cite[Theorem~3.1]{HaraHardy} of the boundary
condition in Section~\ref{sec:geometry} requires $\eta f\in W^{1,p}(D)$ and
\[
\int_D |\eta f|^p V_{F,p}\,dx<\infty,
\]
for every $\eta\in C_c^\infty(U)$, where $F=\overline{\partial D\cap U}$.

\begin{corollary}
Let $D$, $\xi$, $r$, and $U$ be as in Theorem~\ref{thm:potential}, and let $F\subset\partial D$ be closed.
There is a Hardy constant $C_{\mathrm{Hardy}}=C_{\mathrm{Hardy}}(n,p)>0$ such that, for $Q=\tau V_{F,p}$ and $\tau>-1/C_{\mathrm{Hardy}}$,
both estimates of Theorem~\ref{thm:potential} hold uniformly in $F$.
The constants depend only on $n$, $p$, $A_1$, $A_2$, $|\tau|$, and $(1-C_{\mathrm{Hardy}}\tau_-)^{-1}$,
where $\tau_-=\max\{-\tau,0\}$.
\end{corollary}
\begin{proof}
The ratio in \eqref{eq:hardyweight} belongs to $[0,1]$ and is zero for $s<\dist(x,F)$, so $V_{F,p}\le\delta_D^{-p}$.
Also $V_{F,p}\le V_{\R^{n}\setminus D,p}$ by monotonicity of capacity. The capacitary Hardy inequality
\cite[Theorem~2.1]{HaraHardy} gives
\[
\int_D V_{\R^{n}\setminus D,p}|\varphi|^p\,dx
\le C_{\mathrm{Hardy}}\int_D|\nabla\varphi|^p\,dx
\]
for every $\varphi\in W_0^{1,p}(D)$.
Thus the pointwise bound holds with $C_Q=|\tau|$, and \eqref{eq:negative-form} holds with
$C_+=C_{\mathrm{Hardy}}\max\{\tau,0\}$ and $\kappa=1-C_{\mathrm{Hardy}}\tau_->0$.
\end{proof}

\subsection{Mixed Dirichlet--Robin boundary conditions}

Put $U=B(\xi,Lr)$ as in Theorem~\ref{thm:bhp}. Fix a closed set $F\subset\partial D$ and a nonnegative Radon measure $\sigma$ on $\partial D\cap U$
with $\sigma(F\cap U)=0$.
Assume that for every smooth function $\varphi$ compactly supported in $U$,
\begin{equation}\label{eq:robin-trace}
\int_{\partial D\cap U}|\varphi|^p\,d\sigma
\le C_\sigma\int_{D\cap U} (|\nabla\varphi|^p+r^{-p}|\varphi|^p)\,dx .
\end{equation}
By the Sobolev extension theorem for uniform domains \cite{JonesExt}, followed by mollification and
localization, every Sobolev function supported in a compact subset of $U$ relative to $\overline{D}$ can be
approximated in $W^{1,p}(D)$ by restrictions of functions in $C_c^\infty(U)$.
Thus \eqref{eq:robin-trace} defines the trace $T$ of such Sobolev functions by completion.
Local traces are defined using cutoffs. By approximation, the trace commutes with truncations and
with multiplication by smooth cutoffs.

\begin{theorem}
Assume the geometric hypotheses of Theorem~\ref{thm:bhp} and the trace inequality \eqref{eq:robin-trace}. Let $u$ and
$v$ be positive weak solutions to the homogeneous mixed problem with the same Dirichlet set $F$ and Robin measure $\sigma$. Then \eqref{eq:bhp}
holds with $C=C(n,p,A_1,A_2,C_\sigma)$. Here a solution $u$ satisfies $\eta u\in W^{1,p}_F(D)$ for every
$\eta\in C_c^\infty(U)$ and
\[
\int_{D\cap U}|\nabla u|^{p-2}\nabla u\cdot\nabla\varphi\,dx+
\int_{\partial D\cap U}(Tu)^{p-1}T\varphi\,d\sigma=0
\]
for every $\varphi\in W^{1,p}_F(D)$ supported in a compact subset of $U$ relative to $\overline{D}$.
\end{theorem}
\begin{proof}
Under the normalization in Section~\ref{sec:geometry}, the measure becomes $r^{p-n}\sigma(\xi+r\,\cdot)$, preserving \eqref{eq:robin-trace}. Interior tests show that $u$ and $v$ are $p$-harmonic, so \eqref{eq:harnack-power} is unchanged. For $\varphi\in W^{1,p}_F(D)$ supported in a compact subset of $B(0,3)$ relative to $\overline{D}$, the extension theorem on uniform domains \cite{JonesExt} and the Euclidean Sobolev inequality give
\[
\|\varphi\|_{L^{q_*}(D)}^p\le C\int_D (|\nabla\varphi|^p+|\varphi|^p)\,dx
\]
for some $q_*>p$ depending only on $n$ and $p$. The extension constant depends only on $n$, $p$, $A_1$, and $A_2$ because the rescaled diameter is bounded below. This inequality replaces the zero-extension Sobolev inequality in Lemma~\ref{lem:quotient}, giving \eqref{eq:gain} with $C\int_D(|\nabla\varphi|^p+|\varphi|^p)\,dx$ on the right.

Truncations fixing zero and smooth cutoff products preserve this space by its defining approximation.
For bounded $\varphi\in W_F^{1,p}(D)$ with compact support relative to $\overline D$ in the ball under consideration,
set $h=v/v(a)$. For fixed $\epsilon>0$, the map $(s,t)\mapsto |s|^p/(t+\epsilon)^{p-1}$ is Lipschitz
for bounded $s$ and $t\ge0$, and vanishes for $s=0$. Approximating $\varphi$ by uniformly bounded functions
that vanish near $F$ shows that $|\varphi|^p/(h+\epsilon)^{p-1}$ belongs to $W_F^{1,p}(D)$. Bounded smooth approximation, first with truncated $h$ and then by passage to the limit in \eqref{eq:robin-trace}, identifies its trace as $|T\varphi|^p/(Th+\epsilon)^{p-1}$. Since $0\le Th/(Th+\epsilon)\le1$, the additional boundary term is at most $\int_{\partial D\cap B(0,L)}|T\varphi|^p\,d\sigma$. By Young's inequality, \eqref{eq:robin-trace}, and monotone convergence, \eqref{eq:log} holds with $C(p,C_\sigma)\int_D(|\nabla\varphi|^p+|\varphi|^p)\,dx$ on the right. Truncation extends this estimate to every such $\varphi$.

Set $w_t=(u-th)_+$. Test the weak equations for $u$ and $th$ with $\eta^p w_t$ and subtract.
Since the trace commutes with truncation, the difference of the Robin terms is
\[
\int_{\partial D\cap B(0,2)}
\eta^p\bigl((Tu)^{p-1}-(tTh)^{p-1}\bigr)(Tu-tTh)_+\,d\sigma\ge0 .
\]
Consequently \eqref{eq:weak-flux} holds. The Robin term is also nonnegative when testing
with $\eta^p u$, giving \eqref{eq:negative-cutoff}. The resulting forms of
\eqref{eq:gain} and \eqref{eq:log} permit the iteration of Theorem~\ref{thm:subsolution}, giving \eqref{eq:anchored-Lp}.

The extension Sobolev inequality and \eqref{eq:negative-cutoff} give \eqref{eq:nested-higher} (the lower-order term is controlled since $s_2-s_1\le1$). The localization in the proof of Theorem~\ref{thm:potential} then gives \eqref{eq:anchored-small}, since the trace inequality is inherited on the smaller boundary balls and the solutions are $p$-harmonic in the interior.
Combining \eqref{eq:anchored-small} with \eqref{eq:harnack-power} and \eqref{eq:layers}
bounds $u/v$ by a constant times $u(a)/v(a)$ on $D\cap B(0,1)$, as in Section~\ref{sec:finish}.
Applying the same bound with $u$ and $v$ interchanged and restoring the scale gives \eqref{eq:bhp}.
\end{proof}

\section{A converse on John domains}

We show that the boundary Harnack principle implies uniformity for bounded John domains satisfying
the $p$-capacity density condition. A bounded domain $D$ is a John domain if there are $x_0\in D$ and
$0<c_J\le1$ such that each $x\in D$ can be joined to
$x_0$ by an arclength-parametrized curve $\gamma$ with $\delta_D(\gamma(t))\ge c_J t$. For positive $p$-harmonic
functions, consider the following property. There exist $L_0>1$, $C_0>0$, and $r_0>0$ such that for every
$\xi\in\partial D$ and $0<r<r_0$, bounded positive $p$-harmonic functions $u$ and $v$ in $D\cap B(\xi,L_0r)$ having
local zero Sobolev boundary values on $\partial D\cap B(\xi,L_0r)$ satisfy
\begin{equation}\label{eq:all}
u(x)v(y)\le C_0u(y)v(x)
\end{equation}
for every pair of points $x$ and $y$ in $D\cap B(\xi,r)$.
Write $\capv(\cdot,B)$ for relative variational capacity. For a set $E\subset B$, the capacity
$\capv(E,B)$ is the infimum of $\int_B|\nabla f|^p\,dx$ over $f\in W_0^{1,p}(B)$ such that $f\ge1$
$p$-quasieverywhere on $E$. The $p$-capacity density condition means that there are
$c_{\mathrm{CDC}}>0$ and $0<r_{\mathrm{CDC}}\le\infty$ such that at every $\xi\in\partial D$ and every
$0<s<r_{\mathrm{CDC}}$,
\begin{equation}\label{eq:cdc}
\capv(B(\xi,s)\setminus D,B(\xi,2s))
\ge c_{\mathrm{CDC}}\,\capv(B(\xi,s),B(\xi,2s)).
\end{equation}

\begin{theorem}\label{thm:converse}
Let $1<p<\infty$, and let $D\subset\R^{n}$ be a bounded John domain satisfying the $p$-capacity density condition. Then
$D$ is uniform if and only if \eqref{eq:all} holds for bounded positive $p$-harmonic functions with the stated boundary
condition. If \eqref{eq:all} holds, the uniformity constants can be chosen to satisfy
\begin{equation}\label{eq:uniformity-constant}
A_1\le C\left(1+\frac{\delta_D(x_0)}{r_0}+\frac{\delta_D(x_0)}{r_{\mathrm{CDC}}}\right),\qquad A_2\le C,
\end{equation}
where $C$ depends only on $n$, $p$, $c_J$, $c_{\mathrm{CDC}}$, $L_0$, and $C_0$.
\end{theorem}

For $p>n$, the relative $p$-capacity of a point is positive. Scaling therefore makes \eqref{eq:cdc} automatic for every
domain, with a constant depending only on $n$ and $p$ and with $r_{\mathrm{CDC}}=\infty$. The characterization for $p=2$
in \cite[Definition~3 and Corollary~2]{AikawaConverse} is formulated in terms of positive harmonic functions vanishing
on the boundary portion except on a polar set. Under \eqref{eq:cdc}, bounded solutions with local zero Sobolev boundary
values vanish continuously at the boundary. Conversely, for bounded positive $p$-harmonic functions, convergence to zero from within $D$ at $p$-quasievery point of the boundary
portion implies local zero Sobolev boundary values by Section~\ref{sec:geometry}. Thus the boundary conditions give the same
characterization under the capacity density condition.
\begin{proof}
If $D$ is uniform, Theorem~\ref{thm:bhp} gives \eqref{eq:all}.

For the converse, put
\[
r_*=\min\left\{\frac{r_0}{8},\frac{r_{\mathrm{CDC}}}{16L_0},\frac{\delta_D(x_0)}{64L_0}\right\}.
\]
Fix $0<r<r_*$. First consider points $x$ and $y$ in $D$ satisfying
\[
|x-y|\le r,\qquad \min\{\delta_D(x),\delta_D(y)\}\ge c_Jr/3.
\]
If $\delta_D(x)>2r$, the segment from $x$ to $y$ has boundary distance at least $r$. Otherwise let $\xi\in\partial D$ be
nearest to $x$, and put $R=4L_0r$. Then $4r<r_0$, $4R<r_{\mathrm{CDC}}$, and
$4R<\delta_D(x_0)/4$. Both $x$ and $y$ lie in $D\cap B(\xi,4r)$. Place closed balls $K_x$ and $K_y$ of radius
$c_JR/8$ with centers at the first exit points of the respective John curves from $B(\xi,2R)$. Each curve travels at least $R$ before exiting $B(\xi,2R)$ since its starting point lies in $B(\xi,R)$.
At the exit point $\gamma(t)$, the bound $\delta_D(\gamma(t))\ge c_Jt$ therefore gives
$\delta_D(\gamma(t))\ge c_JR$. The concentric balls of radius $c_JR/2$ lie in $D\cap B(\xi,4R)$ and are disjoint from
$B(\xi,R)$.

For $z\in\{x,y\}$, let $u_z$ minimize $\int_{D\cap B(\xi,4R)}|\nabla f|^p\,dx$ among functions in $W_0^{1,p}(D\cap B(\xi,4R))$ equal to one on
$K_z$. A smooth cutoff equal to one near $K_z$ and supported in the concentric ball of radius $c_JR/4$ belongs to the
admissible class. The direct method and truncation give $0\le u_z\le1$.
In the annulus of radii $c_JR/8$ and $c_JR/2$ about the center of $K_z$, compare $u_z$ with the radial
$p$-harmonic function taking the values one and zero on the inner and outer spheres. This gives a fixed positive lower
bound for $u_z$ on the sphere of radius $c_JR/4$. The arclength to the center of $K_z$ is at most $2R/c_J$, by the
John inequality and the distance from the center to $\xi$. Along this initial arc, the boundary distance is at least
$\max\{c_Jr/3-t,c_Jt\}\ge c_J^2r/6$ at arclength $t$. Up to the first intersection with the sphere of radius
$c_JR/4$, the distance to $K_z$ is at least $c_JR/8$ and the arc stays in $B(\xi,2R)$. A chain of interior balls
with radii comparable to $c_J^2r/3$, with dilates contained in $(D\cap B(\xi,4R))\setminus K_z$, has length bounded in terms
of $n$, $c_J$, and $L_0$. The interior Harnack inequality gives
\[
u_x(x)\ge c_0,\qquad u_y(y)\ge c_0,
\]
where $0<c_0\le1$ depends only on $n$, $p$, $c_J$, and $L_0$.

The minimizers need not be positive in every component of $D\cap B(\xi,R)$. Put $K_0=\overline{B(x_0,\delta_D(x_0)/8)}$.
The ball $B(x_0,\delta_D(x_0)/2)$ is contained in $D\setminus\overline{D\cap B(\xi,4R)}$, since $4R<\delta_D(x_0)/4$. Let
$g\in W_0^{1,p}(D)$ minimize the Dirichlet energy subject to $g=1$ on $K_0$. The annular comparison and interior Harnack
inequality show that $0<g\le1$ on $D\setminus K_0$; here $D\setminus K_0$ is connected since any path meeting $K_0$ can
be detoured through the surrounding annulus.

For $z\in\{x,y\}$ and $0<b<1$, minimize the Dirichlet energy in $bg+W_0^{1,p}(D\cap B(\xi,4R))$ with value one on $K_z$, and
denote the minimizer by $u_{z,b}$. Since $g$ is $p$-harmonic in $D\cap B(\xi,4R)$, comparison on
$(D\cap B(\xi,4R))\setminus K_z$ gives
\[
bg\le u_{z,b},\qquad u_z\le u_{z,b}\le u_z+b.
\]
The upper bound uses the invariance of the $p$-Laplace equation under addition of constants. Thus $u_{x,b}$ and
$u_{y,b}$ are bounded, positive, and $p$-harmonic in $D\cap B(\xi,R)$, and have local zero Sobolev boundary values on
$\partial D\cap B(\xi,R)$. Apply \eqref{eq:all} at scale $4r$ and let $b\downarrow0$. Since $u_y(x)\le1$, we
obtain
\begin{equation}\label{eq:transfer}
u_x(y)\ge \frac{c_0^2}{C_0}=:2c_1.
\end{equation}

At a point of $\partial(D\cap B(\xi,4R))\cap\partial D$, the complement of $D\cap B(\xi,4R)$ satisfies \eqref{eq:cdc} by monotonicity.
For $z\in\partial(D\cap B(\xi,4R))\cap\partial B(\xi,4R)$, the half of $B(z,s)$ on the outward side of the tangent
hyperplane to $\partial B(\xi,4R)$ at $z$ lies outside $B(\xi,4R)$. By scaling, its $p$-capacity relative to $B(z,2s)$ is bounded
below by a fixed multiple of $\capv(B(z,s),B(z,2s))$. The multiple depends only on $n$ and $p$.
In both cases the bounds hold for radii
less than $c_JR/8$. Moreover, the distance from $K_x$ to $\partial(D\cap B(\xi,4R))$ is at least $7c_JR/8$, so balls of
radius $c_JR/4$ centered on $\partial(D\cap B(\xi,4R))$ avoid $K_x$. On $(D\cap B(\xi,4R))\setminus K_x$, the Sobolev boundary data of $u_x$
are given by the smooth cutoff equal to one near $K_x$ and supported in the concentric ball of radius $c_JR/4$. They vanish in the balls centered on $\partial(D\cap B(\xi,4R))$. The capacity lower
bounds in the Wiener estimate \cite[Corollary~6.36]{HKM}, applied at scale $c_JR/8$, give a power decay. Hence there are
$C\ge1$ and $\alpha_{\mathrm W}>0$ such that
\[
u_x(z)\le C\left(\frac{\delta_{D\cap B(\xi,4R)}(z)}{R}\right)^{\alpha_{\mathrm W}}
\]
for every $z\in D\cap B(\xi,4R)$. The constant $C$ depends only on $n$, $p$, $c_J$, and $c_{\mathrm{CDC}}$, while $\alpha_{\mathrm W}$ depends only on $n$, $p$, and $c_{\mathrm{CDC}}$. Here $\delta_{D\cap B(\xi,4R)}(z)=\dist(z,\partial(D\cap B(\xi,4R)))$. The estimate at distances
$\delta_{D\cap B(\xi,4R)}(z)\ge c_JR/16$ follows from $u_x\le1$ upon increasing $C$. The same boundary decay gives continuous
vanishing on $\partial(D\cap B(\xi,4R))$. Fix
\[
c_{\delta}=\min\Biggl\{\frac{c_J}{16},\frac{c_J}{24L_0},
\Bigl(\frac{c_1}{C}\Bigr)^{1/\alpha_{\mathrm W}}\Biggr\}.
\]
Then $u_x\le c_1$ on $\{z\in D\cap B(\xi,4R):\delta_{D\cap B(\xi,4R)}(z)\le c_{\delta}R\}$,
while $x,y\in\{z\in D\cap B(\xi,4R):\delta_{D\cap B(\xi,4R)}(z)>c_{\delta}R\}$ and $K_x\cup K_y\subset\{z\in D\cap B(\xi,4R):\delta_{D\cap B(\xi,4R)}(z)>c_{\delta}R\}$.

Let $D_{\mathrm{int}}$ be the component of $\{z\in D\cap B(\xi,4R):\delta_{D\cap B(\xi,4R)}(z)>c_{\delta}R\}$ containing $y$. Its boundary lies on
$\{z\in D\cap B(\xi,4R):\delta_{D\cap B(\xi,4R)}(z)=c_{\delta}R\}$, where the definition of $c_{\delta}$ gives $u_x\le c_1$. If $D_{\mathrm{int}}\cap K_x=\varnothing$, then $u_x$
is $p$-harmonic throughout $D_{\mathrm{int}}$, and the maximum principle gives $u_x(y)\le c_1$, contradicting \eqref{eq:transfer}.
Hence this component contains the center of $K_x$, since it meets $K_x$ and the whole ball lies in the open set. Join
$y$ to the center by a continuous path in the component. A maximal $c_{\delta}R/8$-separated set on the path has
cardinality at most $C(n,c_{\delta})$, by packing in $B(\xi,4R)$. The balls of radius $c_{\delta}R/4$ centered at these
points cover the path and have a connected intersection graph. Joining centers along a simple chain in this graph,
including the short segments to the endpoints, gives a polygonal path of length at most $C(n,c_{\delta})R$ and boundary
distance at least $c_{\delta}R/2$. Join the center of $K_x$ to $x$ along the initial John arc. Thus, for the pairs at
scale $0<r<r_*$ under consideration, there is a curve of length at most $Cr$ and boundary distance at least $cr$, where
$C,c>0$ depend only on $n$, $p$, $c_J$, $c_{\mathrm{CDC}}$, $L_0$, and $C_0$.

Finally take $x',y'\in D$ at distance $d=|x'-y'|>0$. If $d<r_*/3$, follow the John curves from each endpoint for arclength
$d$, stopping at $x_0$ if necessary. The new endpoints are at distance at most $3d$ and have boundary distance at
least $c_Jd$, including at $x_0$ since $d<r_*/3\le\delta_D(x_0)$. Apply the curve construction for points of boundary distance at least $c_Jr/3$ to these endpoints with $r=3d$.
The resulting middle path has length at most $Cd$ and boundary distance at least $cd$. On either
initial piece, the arclength $t$ from the respective endpoint satisfies $t\le c_J^{-1}\delta_D(\gamma(t))$. The total
length is at most $(C+2)d$, and the boundary distance on the middle path is at least $cd$. Therefore the concatenation
satisfies the two inequalities in the definition of a uniform domain with constants depending only on
$n$, $p$, $c_J$, $c_{\mathrm{CDC}}$, $L_0$, and $C_0$.

If $d\ge r_*/3$, the curves through $x_0$ have total length at most
$2\delta_D(x_0)/c_J\le 6\delta_D(x_0)d/(c_Jr_*)$. At each point $z$ of either John curve, the subarc from its starting point has length at most $c_J^{-1}\delta_D(z)$. In both constructions, loops may be erased without increasing either subarc length. Hence the constants of uniformity
can be chosen to satisfy
\[
A_1\le C\max\{1,\delta_D(x_0)/r_*\},\qquad A_2\le C,
\]
where $C$ depends only on $n$, $p$, $c_J$, $c_{\mathrm{CDC}}$, $L_0$, and $C_0$. Substituting the
definition of $r_*$ gives \eqref{eq:uniformity-constant}.
\end{proof}

\section{Failure of the converse without the capacity density condition}\label{sec:example}

Without the capacity density condition, the boundary Harnack principle for harmonic functions does not characterize
uniform domains: removing a closed polar set from a uniform domain may destroy uniformity without affecting the principle
\cite[Section~1]{AikawaCharacterizations}. We strengthen this result by removing closed balls of positive capacity
together with their accumulation point. The resulting John domain admits an $H^1$-extension operator and satisfies the
boundary Harnack principle, although no proper open enlargement differs from it by a polar set.

\begin{theorem}
For every $n\ge3$, there is a bounded nonuniform John domain $D\subset\R^{n}$ that satisfies the scale-invariant
boundary Harnack principle \eqref{eq:all} for the Laplacian. The domain admits a bounded linear extension operator
$H^1(D)\to H^1(\R^{n})$, fails the $2$-capacity density condition, and has the property that $D'\setminus D$ has positive
Newtonian capacity for every proper open enlargement $D'\supsetneq D$.
\end{theorem}
\begin{proof}
Theorem~\ref{thm:bhp} gives common constants $L>1$, $C$, and $\rho_0>0$ for the unit ball and the fixed annulus
$\{x\in\R^{n}:1<|x|<4\}$. Decrease $\rho_0$ so that $L\rho_0<1/4$, and fix $L_0>\max\{10,L,3+2/\rho_0\}$ and
$r_0=\min\{\rho_0,1/(16L_0)\}$.

Put $\Pi=\{x\in\R^{n}:x_n=0\}$ and, for every $j\ge4$, choose a finite $2^{-j}/j$-net of the closed annulus
$\{z\in \Pi:2^{-j-1}\le |z|\le2^{-j}\}$. Enumerate the distinct net points as a sequence $(z_i)_{i\ge1}$, and set
\[
d_i=\dist(z_i,\{0\}\cup\{z_j:j\ge1,\ j\ne i\}),\qquad
\widetilde{\rho}_i=\frac{2^{-i}d_i}{32L_0}.
\]
Let $c_{\mathrm{hole}}>0$ be a dimensional constant to be fixed below. Choose $\rho_i>0$ such that
\begin{equation}\label{eq:hole-smallness}
\rho_i<\frac{\widetilde{\rho}_i}{10},\qquad
\rho_i^{n-2}\widetilde{\rho}_i^{-(2n-3)}\le c_{\mathrm{hole}}2^{-i}.
\end{equation}
Remove the closed balls $K_i=\overline{B(z_i,\rho_i)}$ and the origin from the unit ball:
\[
D=B(0,1)\setminus\bigl(\{0\}\cup\bigcup_{i\ge1}K_i\bigr).
\]
The doubled balls $B(z_i,2\widetilde{\rho}_i)$ are disjoint and lie in $B(0,1/8)$. The only accumulation point of the holes is $0$.

Let $e_n=(0,\ldots,0,1)$. From a point $x\in D\cap B(0,1/2)$ outside the balls $B(z_i,2\rho_i)$,
move in the direction $\pm e_n$ away from $\Pi$
until reaching $\partial B(0,1/2)$. Since $|x-z_i|\ge2\rho_i$, after arclength $t$ the distance to $K_i$ is at least
$(|x-z_i|^2+t^2)^{1/2}-\rho_i\ge t/2$. The distance to $0$ is at least $t$, and the distance to the outer boundary is at
least $1/2$. For $x\in B(z_i,2\rho_i)\setminus K_i$, take the outward radial segment from $x$ to
$\partial B(z_i,2\rho_i)$ as the first part of the curve. By separation of the holes, the boundary distance on this radial segment is at least its arclength from $x$. If its length is $\ell_0$, the boundary distance on the subsequent normal segment at arclength $t$ is at least
$\max\{\ell_0,t/2\}\ge(\ell_0+t)/3$. Outside $B(0,1/2)$, a radial segment reaches this sphere. A spherical arc then joins the
endpoint to $e_n/2$, staying a fixed distance from $\partial D$. Thus $D$ is a John domain.

A uniform curve joining $re_n$ to $-re_n$ would cross $\Pi$ at a point $z$ with $|z|=O(r)$ and $\delta_D(z)\ge cr$. The
nets instead give $\delta_D(z)=o(|z|)$ as $z\to0$ along $\Pi\cap D$; hence no such uniformity constant exists. At a
point of $\partial K_i$, the relative $2$-capacity ratio at scale $d_i/4$ is at most $C(\rho_i/d_i)^{n-2}$, which tends
to zero by \eqref{eq:hole-smallness}. Every neighborhood of a point of $D^c$ meets the interior of $D^c$, including at
$0$, where holes accumulate. Consequently every proper open enlargement adds an open ball and therefore a set of
positive Newtonian capacity.

To construct an extension operator, subtract the mean of $f\in H^1(D)$ on each annulus $B(z_i,2\rho_i)\setminus K_i$,
apply a rescaled bounded extension operator for $B(0,2)\setminus\overline{B(0,1)}$, and restore the mean inside $K_i$.
The Poincar\'{e} inequality gives
\[
\begin{aligned}
\int_{K_i}|\nabla\widetilde{f}|^2\,dx
&\le C\int_{B(z_i,2\rho_i)\setminus K_i}|\nabla f|^2\,dx,\\
\int_{K_i}|\widetilde{f}|^2\,dx
&\le C\int_{B(z_i,2\rho_i)\setminus K_i}(|f|^2+\rho_i^2|\nabla f|^2)\,dx.
\end{aligned}
\]
The annuli are disjoint, so the estimates sum. Since a singleton has zero $2$-capacity for $n\ge3$, cutoffs with
vanishing $L^2$ gradient norm justify the weak derivative identity across $0$. Thus $\widetilde{f}$ belongs to
$H^1(B(0,1))$. Extension from the unit ball completes the construction.

By the definition of $r_0$, $L_0r<1/16$ whenever $0<r<r_0$. By regularity of the spherical boundary, a bounded
harmonic function with local zero Sobolev boundary values extends continuously to each smooth boundary point with value zero.
Among the points of $\partial D$, only the origin, which is polar, requires a separate argument
in the maximum principle. For $b>0$, subtract $b|x|^{2-n}$ from a
harmonic difference that is bounded above, apply the maximum principle away from a small ball about $0$, and let first the
radius and then $b$ tend to zero.

If $\xi\in\partial B(0,1)$, the domain agrees with the unit ball near $\xi$, and Theorem~\ref{thm:bhp} applies. Suppose
$\xi\in\partial K_i$ and $B(\xi,L_0r)$ meets no other hole. When $r<\rho_0 \rho_i$, the local domain agrees with the
annulus $\rho_i<|x-z_i|<4\rho_i$ in the ball required by Theorem~\ref{thm:bhp}; scaling that theorem gives the
comparison. When $r\ge\rho_0 \rho_i$, the sphere $\partial B(z_i,\rho_i+2r)$ encloses $D\cap B(\xi,r)$, and its
$r/2$-neighborhood lies in $D\cap B(\xi,L_0r)$ by the choice of $L_0$. A chain consisting of a bounded number of balls
of radius comparable to $r$, following a great-circle arc on the sphere, gives
\[
\sup_{\partial B(z_i,\rho_i+2r)}u
\le C\inf_{\partial B(z_i,\rho_i+2r)}u.
\]
Applying the Harnack inequality to $v$ along the same chain gives the corresponding bound for $v$.
Applying the maximum principle to $u-Cv$ and $cv-u$, with $c$ and $C$ the bounds for $u/v$ on the sphere, gives
$cv\le u\le Cv$ in $D\cap B(\xi,r)$. A ball centered at $0$ necessarily meets infinitely many holes, so these cases
exhaust the boundary balls meeting at most one hole.

Suppose $\xi$ lies on the inner boundary and $B(\xi,L_0r)$ meets at least two holes. Since $|\xi|<1/8$ and $5r<1/16$, we
have $B(\xi,5r)\subset B(0,1/4)$. For distinct holes $K_i$ and $K_j$ meeting $B(\xi,L_0r)$, separation gives
$\rho_i+\rho_j\le |z_i-z_j|/5$. Since both holes meet $B(\xi,L_0r)$, we have
\[
|z_i-z_j|\le 2L_0r+\rho_i+\rho_j\le 2L_0r+\tfrac{1}{5}|z_i-z_j|.
\]
Thus $d_i\le3L_0r$ for every hole $K_i$ meeting $B(\xi,L_0r)$. If $\xi=0$ or $\xi\in\partial K_j$ with $j\ne i$, then
$d_i\le2|z_i-\xi|$ by separation. Hence, if $B(z_i,\widetilde{\rho}_i)$ meets $B(\xi,5r)$, then
\[
|z_i-\xi|<5r+\widetilde{\rho}_i\le5r+\frac{|z_i-\xi|}{16L_0},
\]
which gives $|z_i-\xi|<L_0r$ since $L_0>10$. In the remaining case $\xi\in\partial K_i$, the hole $K_i$ already meets
$B(\xi,L_0r)$. Thus every $B(z_i,\widetilde{\rho}_i)$ meeting $B(\xi,5r)$ corresponds to a hole meeting $B(\xi,L_0r)$. The set of radii
of spheres centered at $\xi$ that meet these balls has length at most
\[
\sum_{K_i\cap B(\xi,L_0r)\ne\varnothing}2\widetilde{\rho}_i\le \frac{6r}{32}\sum_{i\ge1}2^{-i}=\frac{3r}{16}<r.
\]
Choose $s_1\in(2r,3r)$ and $s_2\in(4r,5r)$ so that $\partial B(\xi,s_1)$ and $\partial B(\xi,s_2)$ avoid all $B(z_i,\widetilde{\rho}_i)$ and
the origin. Both spheres lie in $D$, and every hole meeting $B(\xi,s_2)$ is contained in that ball. For each such hole and every $x\in\partial B(\xi,s_1)$, we have
\begin{equation}\label{eq:holes-separation}
|x-z_i|\ge \widetilde{\rho}_i,\qquad
\dist(K_i,\partial B(\xi,s_2))\ge \widetilde{\rho}_i-\rho_i\ge\tfrac{9}{10}\widetilde{\rho}_i.
\end{equation}

Let $u$ be a bounded positive harmonic function in $D\cap B(\xi,L_0r)$ with local zero Sobolev
boundary values on $\partial D\cap B(\xi,L_0r)$. Let $u^*$ be the harmonic extension to the ball $B(\xi,s_2)$
of the values of $u$ on $\partial B(\xi,s_2)$. In particular, $u^*(\xi)>0$. The Poisson kernel of a ball,
together with $s_1/s_2<3/4$, gives
\begin{equation}\label{eq:poisson-comparison}
\begin{aligned}
c_n u^*(\xi)&\le u^*(x)\le C_n u^*(\xi),\\
\sup_{K_i}u^*&\le C_n\left(\frac{s_2}{\widetilde{\rho}_i}\right)^{n-1}u^*(\xi),
\end{aligned}
\end{equation}
where the first estimate holds for every $x\in\partial B(\xi,s_1)$ and the second for every hole $K_i\subset B(\xi,s_2)$.
Indeed, for $y\in B(\xi,s_2)$ and $z\in\partial B(\xi,s_2)$, the ratio of the Poisson kernels at $y$ and at the center satisfies the estimate
\[
\frac{s_2^{n-2}(s_2^2-|y-\xi|^2)}{|y-z|^n}
\le 2\left(\frac{s_2}{\delta_{B(\xi,s_2)}(y)}\right)^{n-1}.
\]

For $y\in K_i$, \eqref{eq:holes-separation} gives $\delta_{B(\xi,s_2)}(y)\ge9\widetilde{\rho}_i/10$. Integrating against the positive boundary data yields
the second bound in \eqref{eq:poisson-comparison}. Set
\[
W_i(x)=\bigl(\sup_{K_i}u^*\bigr)\left(\frac{\rho_i}{|x-z_i|}\right)^{n-2},
\qquad W(x)=\sum_{K_i\subset B(\xi,s_2)}W_i(x).
\]
Each $W_i$ is nonnegative and harmonic on $D\cap B(\xi,s_2)$, and $W_i=\sup_{K_i}u^*$ on $\partial K_i$. By \eqref{eq:hole-smallness} and
\eqref{eq:poisson-comparison},
\[
\bigl(\sup_{K_i}u^*\bigr) \rho_i^{n-2}\le C_n u^*(\xi) s_2^{n-1}c_{\mathrm{hole}}2^{-i}\widetilde{\rho}_i^{n-2}.
\]
This makes the series locally uniformly convergent in $D\cap B(\xi,s_2)$. On $\partial B(\xi,s_1)$,
\eqref{eq:holes-separation} gives
\begin{equation}\label{eq:hole-loss}
0\le W(x)\le C_nc_{\mathrm{hole}} u^*(\xi),
\end{equation}
where $s_2<1$ and $\sum_{i=1}^{\infty}2^{-i}=1$ have been used.

The functions $u-u^*$ and $u^*-u-W$ are harmonic in $D\cap B(\xi,s_2)$ and have nonpositive boundary upper limits on
$\partial B(\xi,s_2)$ and on every $\partial K_i$. At each point of $\partial K_i$, $u$ tends to
zero and the lower limit of $W$ is at least the boundary value $W_i=\sup_{K_i}u^*\ge u^*$.
Applying the maximum principle after subtracting $b|x|^{2-n}$ from each difference and passing to the limits as described for the polar point $0$, we obtain
\[
0\le u^*-u\le W
\]
in $D\cap B(\xi,s_2)$.
Choose $c_{\mathrm{hole}}$ so that $C_nc_{\mathrm{hole}}\le c_n/2$, where $C_n$ is the constant in \eqref{eq:hole-loss} and $c_n$ the
lower-bound constant in \eqref{eq:poisson-comparison}. Then \eqref{eq:poisson-comparison} and \eqref{eq:hole-loss} give, on $\partial B(\xi,s_1)$,
\begin{equation}\label{eq:middle-sphere}
c u^*(\xi)\le u(x)\le C u^*(\xi),
\end{equation}
with dimensional constants independent of the holes, $\xi$, and $r$. Applying \eqref{eq:middle-sphere} to $v$ as well,
we obtain on $\partial B(\xi,s_1)$
\[
\frac{c}{C}\frac{u^*(\xi)}{v^*(\xi)}v\le u\le\frac{C}{c}\frac{u^*(\xi)}{v^*(\xi)}v.
\]
By the maximum principle, both inequalities hold in $D\cap B(\xi,s_1)$. Evaluating these bounds at any two points of
$D\cap B(\xi,r)$ proves \eqref{eq:all} with $C_0=(C/c)^2$, including when the points belong to different components.
\end{proof}

\section{Failure of boundary continuity for the quotient}\label{sec:quotient-discontinuity}

Under the hypotheses of Theorem~\ref{thm:convex-weighted-bhp}, the quotient of two positive solutions
can fail to have a limit at a boundary point where both solutions have local zero Sobolev boundary values and the weighted
capacity density condition holds. Take the uniform domain $D=B(0,1)\setminus\{0\}\subset\R^2$ and the $A_2$ weight
$\omega(x)=|x|^{-1}$. In the polar frame $e_r,e_\theta$, consider the convex energy density
\[
\Phi(x,X)=\frac{1}{2}\max\{|X\cdot e_r|^2,|X\cdot e_\theta|^2\}.
\]
A related polar construction appears in \cite[Example~6.1]{BBEZ}. The subdifferential
$\partial_X\Phi(x,\cdot)$ is monotone and homogeneous of degree one. Each subgradient $\mathcal F$ is a convex
combination of the gradients of the active quadratic terms, so $|\mathcal F|\le |X|$ and
$\mathcal F\cdot X=2\Phi(x,X)\ge |X|^2/2$.

Let $w(r,\theta)=r b(\theta)$, where $b$ is smooth, positive, and $2\pi$-periodic with $|b'|<b$.
The radial component of $\nabla w=b e_r+b'e_\theta$ determines the maximum in $\Phi$.
Hence $\mathcal F_w=b(\theta)e_r$, and the polar divergence formula gives
\[
\operatorname{div}(\omega \mathcal F_w)=\frac{1}{r}\partial_r\bigl(b(\theta)\bigr)=0
\qquad\text{in }D.
\]
Thus $w$ is a weak solution to \eqref{eq:weighted}. Set $d\nu=\omega\,dx=dr\,d\theta$ and fix
$\eta\in C_c^\infty(B(0,1))$. Choose a smooth radial cutoff $\chi_\varepsilon$ that vanishes on
$B(0,\varepsilon)$, equals one outside $B(0,2\varepsilon)$, and has gradient bounded by $C/\varepsilon$.
Since $w=O(r)$ and $|\nabla w|=O(1)$, the squared $H^{1,2}(D;\nu)$ norm of
$(1-\chi_\varepsilon)\eta w$ is $O(\varepsilon)$. Hence $\eta w\in H_0^{1,2}(D;\nu)$.

The weighted capacity density condition holds at the origin. To see this, fix $0\le t<R<1$. Every admissible test function
$\varphi\in C_c^\infty(B(0,R))$ is at least one on $\overline{B(0,t)}$, interpreted as $\{0\}$
when $t=0$. By the Cauchy--Schwarz inequality on each ray,
\[
1\le (R-t)\int_t^R |\partial_r\varphi(r,\theta)|^2\,dr.
\]
Integrating in $\theta$ gives the lower bound $2\pi/(R-t)$ for the weighted Dirichlet energy.
For the upper bound, use radial profiles that equal one up to radius $t+\delta$,
decrease linearly to zero at $R-\delta$, and vanish beyond that radius. Smoothing these
profiles and letting $\delta\downarrow0$ gives the same bound for the capacity.
In particular, for $0<s<1/2$,
\[
\frac{\operatorname{cap}_{2,\nu}(\{0\},B(0,2s))}
     {\operatorname{cap}_{2,\nu}(\overline{B(0,s)},B(0,2s))}=\frac{1}{2}.
\]

Taking $b=1$ and $b=2+\cos\theta$ gives two positive solutions $u$ and $v$.
Their quotient $v/u=2+\cos\theta$ lies between $1$ and $3$ and attains both values
in every $D\cap B(0,s)$, $0<s<1$. Its oscillation is therefore $2$ at every scale.

\section*{Acknowledgments}
This work was supported by JSPS KAKENHI Grant Numbers 21K03281 and 23H03798.
The author used ChatGPT (OpenAI) extensively throughout the research and writing process.
Motivated by the limitations of his previous approach~\cite{HaraBHP}, the author proposed replacing the direct analysis
of comparison differences with a reduction to interior problems and the use of energy estimates.
Throughout the development of the proofs, the author provided mathematical suggestions, reconsidered
assumptions, and refined the arguments and their exposition, including the use of the quadratic polynomial \eqref{eq:cancellation-polynomial}
to explain the cancellation of cross terms. ChatGPT assisted in developing these ideas, exploring alternative
approaches, investigating related literature, and preparing the manuscript. The author takes full
responsibility for the mathematical content and the final manuscript.

\end{document}